\documentclass[12pt]{article}
\usepackage{amsmath,amssymb,amsthm}
\usepackage[T1]{fontenc}
\usepackage{comment}
\usepackage[utf8]{inputenc}
\usepackage{xcolor}
\usepackage{url}
\usepackage{cancel}
\usepackage[normalem]{ulem}
\usepackage{tikz-cd}

\newif\ifshowrevisions
\showrevisionstrue

\newtheorem{theorem}{Theorem}[section]
\newtheorem{lemma}{Lemma}[section]
\newtheorem{remark}{Remark}[section]
\newtheorem{example}{Example}[section]
\newtheorem{corollary}{Corollary}[section]

\newcommand{\C}{\mathbb C}
\newcommand{\Z}{\mathbb Z}
\newcommand{\N}{\mathbb N}
\newcommand{\A}{\mathcal A}

\newcommand{\R}{\mathbb R}

\newtheorem{definition}{Definition}[section]
\newtheorem{proposition}{Proposition}[section]

\newcommand{\la}{\langle}
\newcommand{\ra}{\rangle}
\newcommand{\be}{\begin{equation}}
\newcommand{\ee}{\end{equation}}

\title{Discrete Witt algebras and \\ generalized Poincar\'e-Dulac normal forms} 
\author{ Abdul Salam Jarrah$^1$,  Tatjana Petek$^{2,3}$ and Valery G.~Romanovski$^{2,4,5}$\\
$^1${\it Department of Mathematics and Statistics}\\{\it American University of Sharjah,  Sharjah, UAE}\\
$^2${\it Faculty of Electrical Engineering and Computer Science,} \\ 
{\it University of Maribor,
 Koro\v ska cesta 46, SI-2000 Maribor, Slovenia}\\
 $^3${\it Institute of Mathematics, Physics and Mechanics,}\\
{\it Jadranska 19, SI-1000 Ljubljana, Slovenia}\\
$^4${\it Center for Applied Mathematics and Theoretical Physics,}\\
{\it Mladinska 3, SI-2000 Maribor, Slovenia}\\
$^5${\it Faculty of Natural Science and Mathematics,}\\ {\it  University of Maribor,
Koro\v ska cesta 160, SI-2000 Maribor, Slovenia}\\
}
\date{}
\begin{document}
\maketitle
\maketitle



\begin{abstract}
We introduce discrete Witt algebras, a class of graded Lie
algebras extending the framework of generalized Witt algebras
of Kawamoto and \DJ okovi\'c--Zhao. They are determined by a
degree map $L:\Z^\ell\to\C^n$, an index set
$S\subseteq\Z^\ell$ that need not be closed under addition,
and coefficient spaces depending on the index.
 Particular cases include a Lie algebra isomorphic to the
Lie algebra of polynomial vector fields vanishing at the
origin, whose construction is motivated by Bruno's
representation of vector fields, and discrete Witt algebras
associated with families of differential systems.

We characterize when the
natural embedding of a discrete Witt algebra into a
generalized Witt algebra preserves the Lie bracket,
and establish conditions for faithful realization by
vector fields. Then we define Poincar\'e-Dulac normal forms of elements of these algebras. 
The normalization procedure involves only numerical
coefficient vectors, their indices, and the degree map,
without explicitly involving phase or parameter variables.
Under suitable assumptions on the degree map, the normal
form computed once for a family of systems yields a normal
form of every member.
For polynomial vector fields with diagonal linear part,
finite-dimensional Lie closure of the nonlinear homogeneous
components provides a sufficient condition for analytic
normalization to a polynomial Poincar\'e--Dulac normal form.
\end{abstract}

\section{Introduction}


The Poincar\'e--Dulac normal form theory is one of the
fundamental tools in the local qualitative study of
differential equations. It provides a systematic
procedure for simplifying a vector field near an
equilibrium by successive changes of coordinates.
The resulting normal forms reveal important features
of the local dynamics, including resonances, first
integrals, and symmetries. 

{
Consider an  $n$-dimensional  system of differential equations  
\be \label{sys}
\dot x=Ax+\widetilde{f}(x)=f(x),
\ee 
where $A=(a_{ij})$ is an arbitrary
$n\times n$ matrix and $\widetilde f(x)$ is a
formal or analytic power series vector field
containing only terms of degree at
least two.
 Let $A=A_s+A_n$ be the Jordan--Chevalley
decomposition of $A$, where $A_s$ is
semisimple, $A_n$ is nilpotent, and
$[A_s,A_n]=0$.
System \eqref{sys} is said to be in
\emph{Poincar\'e--Dulac normal form}
if $[A_sx,f(x)]=0$.

The classical Poincar\'e--Dulac theorem
establishes that every analytic or formal
vector field vanishing at the origin
can be transformed into Poincar\'e--Dulac
normal form by a formal change of
coordinates tangent to the identity.
However,  in the case when {{$f(x)$}} is analytic, the existence of a formal normalizing
transformation does not guarantee  convergence of the normalizing transformation.
The problem of convergence therefore became one
of the central questions in normal form theory.
The first convergence results go back to Poincar\'e,
who established convergence under suitable
assumptions on the eigenvalues of the linearization.
Subsequent advances were made by Siegel
\cite{Siegel}, who introduced Diophantine conditions
to control small divisors, and by Pliss \cite{Pliss}, who
extended Siegel's condition  to resonant systems
admitting a linear normal form. Both Poincar\'e  and Siegel used the majorant method, but Pliss   introduced a new approach  applying  the ideas of  Newton's method.

In 1971, Bruno \cite{BruB} made fundamental
contributions to the theory of normal forms
of ODEs and maps, establishing convergence
of normalizing transformations under the
following two conditions:
\begin{itemize}
\item an algebraic condition, Condition $A$,
on the structure of the normal form;
\item an arithmetic condition, Condition
$\omega$, on the eigenvalues of the linear
part.
\end{itemize}

In the case of one-dimensional germs
of holomorphic diffeomorphisms with an
irrationally indifferent fixed point,
Yoccoz \cite{Yoc88,Yoc95} established
the optimality of Bruno's condition
$\omega$ for analytic linearization (the results of  \cite{Yoc95} are among those  for which   he was awarded a Fields Medal in 1994 \cite{MR1367353}).

In his investigations of convergence, Bruno
\cite{Bru62,BruB} employed an alternative
representation of the vector field
\eqref{sys}, namely
\begin{equation}\label{sysB}
\dot x_i
=
x_i\sum_{P\in\mathbf N_i}f_{iP}x^P,
\qquad i=1,\ldots,n,
\end{equation}
where $P=(p_1,\dots, p_n)$, $x^P=x_1^{p_1}x_2^{p_2}\cdots x_n^{p_n} $, 
\[
\mathbf N_i
=
\left\{
P\in\mathbb Z^n:
p_i\ge-1,\
p_j\ge0\ (j\ne i),\
\|P\|\ge0
\right\}
\]
and
$
\|P\|=p_1+\cdots+p_n.
$
Set
\be \label{BrSet}
\mathbf N=\bigcup_{i=1}^n\mathbf N_i.
\ee
We call $\mathbf N$ the \emph{Bruno set}.

In \cite{PetekRomanovski2026}, it was
proposed to express \eqref{sysB} in the
equivalent vector form
\begin{equation}\label{sysF}
\dot x
=
\sum_{P\in\mathbf N}
(F_P\odot x)x^P,
\end{equation}
where $
F_P=(f_{1P},\ldots,f_{nP})
$
and $\odot$ denotes componentwise
multiplication (Hadamard product).
Here we put $f_{iP}=0$ whenever $P\notin\mathbf N_i$.

For each $P\in\mathbf N$, define
\begin{equation}\label{WP}
W_P=
\begin{cases}
\mathbb C^n,
& P\in\mathbb N_0^n,\\[2mm]
\mathbb C e_i,
& p_i=-1.
\end{cases}
\end{equation}
In the second case, the index $i$ is
uniquely determined by $P$.

For $F\in W_P$, let $(F)_P$ denote
a formal symbol of degree $P$, with
the vector space operations
\[
(F)_P+(G)_P=(F+G)_P,
\qquad
c(F)_P=(cF)_P.
\]
By convention, $(0)_P=0$.

Set
\[
\mathcal B_P
=
\{(F)_P:F\in W_P\},
\]
and
\begin{equation}\label{Bvs}
\mathcal B
=
\bigoplus_{P\in\mathbf N}\mathcal B_P.
\end{equation}

Thus $\mathcal B$ is a $\Z^n$-graded
vector space supported on $\mathbf N$,
whose elements are finite sums of
homogeneous symbols. It is
isomorphic to the vector space of
polynomial vector fields vanishing
at the origin under the map
\[
\mathfrak T
\left(
\sum_{P\in\mathbf N}(F_P)_P
\right)
=
\sum_{P\in\mathbf N}(F_P\odot x)x^P.
\]
We call $\mathcal B$ the
\emph{Bruno vector space}.

The representation of vector fields in
the form \eqref{sysB}, or equivalently
\eqref{sysF}, is one of the cornerstones
of Bruno's approach to the study of
convergence. However, differentiation
does not directly preserve the structure
of these representations. In particular,
when computing Lie brackets, one has
to differentiate the components of
the vector fields and subsequently
reorganize the resulting expressions
to recover Bruno's representation.
This makes computations cumbersome and
explains why Bruno \cite{BruB} frequently
switches between the representations
\eqref{sys} and \eqref{sysB} and why  this paper is difficult to understand.

In \cite{PetekRomanovski2026}, the authors
introduced a Lie bracket directly on the
space $\mathcal B$ of homogeneous symbols, equivalently, on the vector fields of the form  \eqref{sysF}.
This allows computations to be performed
within Bruno's representation, without
repeatedly returning to the standard
representation.  As it is demonstrated in \cite{RW}, this considerably  simplifies
the  proofs of
 results of Bruno and some results of 
Stolovitch \cite{St}.

The bracket of \cite{PetekRomanovski2026} was designed for
\emph{families} of systems \eqref{sysF}, in which the coefficients
$f_{iP}$ are independent parameters $a_1,\ldots,a_\ell$.
For such families, it is important
to keep track of the dependence of
the normal form coefficients on the
parameters. The natural bookkeeping
records each monomial $a^\mu$ in the parameters by its exponent
vector $\mu\in\mathbb N_0^\ell$, the \emph{index}, and assigns to it
the exponent $L(\mu)\in\Z^n$ of the phase monomial it multiplies.
The map $L$ is additive but, in general, not injective: different
monomials in the parameters may multiply the same phase monomial.

The  Lie algebra introduced in \cite{PetekRomanovski2026} is
closely related to the theory
of generalized Witt algebras.
Such algebras were studied by
Kawamoto \cite{Kawamoto1986}
and by \DJ okovi\'c and Zhao
\cite{DjokovicZhao1998}, among others.
Their constructions involve
additive groups and spaces of
commuting derivations, leading
to Lie algebras with homogeneous
components indexed by elements
of an additive group.

The present paper develops a framework that contains both
constructions.
Its basic data are an \emph{index group}
$\Z^\ell$, an additive \emph{degree map}
$L:\Z^\ell\to\C^n$, a set of admissible
indices $S\subseteq\Z^\ell$, and coefficient
spaces $W_\mu\subseteq\C^n$ depending
on the index $\mu$.
 The bracket of two homogeneous elements
is the generalized Witt bracket with the pairing
$\varphi(F,\mu)=\langle L(\mu),F\rangle$; every admissible pairing on
$\C^n\times\Z^\ell$ is of this form. Three features distinguish the
resulting \emph{discrete Witt algebras} from algebras of Laurent
vector  and generalized Witt algebras of  \DJ okovi\'c and Zhao:
\begin{itemize}
\item the set $S$ need not be closed under addition, as for the Bruno
set $\mathbf N$, and brackets leaving $S$ are truncated;
\item the coefficient spaces depend on the index;
\item the degree map need not be injective: in families of systems,
the index records a monomial in the parameters and $L$ assigns to it
the corresponding monomial in the phase variables, so that different
indices may have the same exponent. The degree map need not be
integral either, which allows quasi-monomial exponents.
\end{itemize}

When $L$ is the identity and the support is closed under addition,
one recovers subalgebras of Laurent vector fields; in general, the
realization gives a differential system depending on  parameters. 

Although Bruno employed the representation
of vector fields underlying the vector space
$\mathcal B$ in \cite{Bru62,BruB}, he did not
introduce the abstract vector space of
homogeneous symbols or equip it with a
Lie algebra structure.
A Lie bracket on parameter-indexed symbols
was introduced in \cite{PetekRomanovski2023}
(see also \cite{PetekRomanovski2026}), but  because of the relation these algebras with Bruno's representation of vector fields  
we call the discrete Witt algebras associated with Bruno's
 exponent set $\mathbf N$
and the corresponding restrictions
on the coefficient spaces 
\emph{Bruno--Witt algebras}. 


Independently, Arzhantsev, Gaifullin and
Lopatkin \cite{Arzhanetal2025} studied Lie
algebras generated by derivations of polynomial
rings that are homogeneous with respect to
the fine $\Z^n$-grading. Their representation
of homogeneous Laurent polynomial derivations
is similar  to the representation
\eqref{sysF}, and their bracket formula
coincides with \eqref{eq:BL} defined below  in the case
$L=\mathrm{id}$.
The polynomial Bruno--Witt algebra is
isomorphic to the subalgebra of their
derivation algebra consisting of polynomial
vector fields vanishing at the origin
(Remark~\ref{rem:AGL}).

Discrete Witt algebras introduced in this paper  provide a convenient framework for
Poincar\'e--Dulac normalization. Since the adjoint action of a
semisimple linear part is diagonal on homogeneous components, the
homological equation reduces to  equations of the form
$\langle\lambda,L(\mu)\rangle\,c=b$, one for each index. 
This framework allows us to develop the Poincar\'e--Dulac normal form
theory beyond formal power series vector fields. The normalization
procedure 
and the finiteness results are proved at the level of the abstract  
algebra, using only the bracket of the coefficient vectors and an
order on the index set. They therefore apply equally to formal series
 vector fields, Laurent vector fields indexed by a monoid,  to families of systems with
parameters, and to discrete Witt algebras that need not be realized by
vector fields at all.

The paper is organized as follows. 
Section~\ref{sec:LB} recalls generalized Witt algebras, introduces
the degree map, the discrete Witt algebras and their realizations,  
monoidal generalized Witt algebras, and
Bruno--Witt algebras.
Section~\ref{sec:completion} constructs the Lie algebras of formal
series, studies index sets with finite decompositions and formal Lie transformations.
{
Section~\ref{sec:normalization} establishes the one-step and the full
formal normalization theorems, their compatibility with the
realization,  and  normal
forms under finite-dimensional closure.}
Section~\ref{sec:conclusions} contains concluding remarks.

}

\section{
Discrete Witt  algebras}
\label{sec:LB}

\subsection{Generalized Witt algebras}\label{sec:LBs1}

Throughout, $e_1,\ldots,e_n$ denote
the standard coordinate vectors of $\C^n$,
whereas $\varepsilon_1,\ldots,\varepsilon_\ell$
denote the standard generators of $\Z^\ell$.
 Here $n$ is the number of
phase variables, and $\ell$ will be the rank of the index group. We
use the bilinear pairing
\[
\langle P,F\rangle=\sum_{i=1}^n p_iF_i ,
\qquad P,F\in\C^n ,
\]
without complex conjugation. \emph{A vector field
$X=(X_1,\ldots,X_n)$ is identified with the derivation
$\sum_iX_i\partial_{x_i}$.} All vector spaces and Lie algebras are
over $\C$.

We begin by recalling the construction of generalized Witt algebras
studied by \DJ okovi\'c and Zhao
\cite[Section~2]{DjokovicZhao1998}, which
generalizes an earlier construction of  
Kawamoto \cite{Kawamoto1986}.

Let $\Gamma$ be an additive abelian group and let $T$ be a vector
space over $\C$. Denote by $\C[\Gamma]$ the group algebra of
$\Gamma$, with basis elements $t^a$, $a\in\Gamma$, and
multiplication $t^at^b=t^{a+b}$. Let
\[
\varphi:T\times\Gamma\longrightarrow\C
\]
be a map that is linear in its first argument and additive in its
second argument. On the vector space
\[
W(\Gamma,T,\varphi)=\C[\Gamma]\otimes_{\C}T
\]
define the bilinear operation
\begin{equation}\label{eq:GWbracket}
[t^a\otimes u,t^b\otimes v]
=t^{a+b}\otimes\bigl(\varphi(u,b)v-\varphi(v,a)u\bigr).
\end{equation}
This operation is a Lie bracket introduced in  \cite{DjokovicZhao1998}, and
$W(\Gamma,T,\varphi)$ is called a \emph{generalized Witt algebra}.

The algebra has a natural $\Gamma$-grading
\[
W(\Gamma,T,\varphi)
=
\bigoplus_{a\in\Gamma}W_a,
\qquad
W_a=t^a\otimes T,
\]
satisfying
\[
[W_a,W_b]\subseteq W_{a+b}.
\]
Since $\varphi(u,0)=0$ for all $u\in T$,
the homogeneous component $W_0$ is
an abelian Lie subalgebra, and
\[
[1\otimes u,t^a\otimes v]
=
\varphi(u,a)t^a\otimes v.
\]

\paragraph{Degree maps.}
We are interested in the case $\Gamma=\Z^\ell$ and $T=\C^n$. Every
admissible $\varphi$ is then given by an additive map
$\Z^\ell\to\C^n$.

\begin{lemma}\label{lem:allpairings}
Let $\varphi:\C^n\times\Z^\ell\to\C$ be linear in the first and
additive in the second argument. Then there is a unique additive map
\[
L:\Z^\ell\longrightarrow\C^n
\]
such that
\[
\varphi(F,\mu)=\langle L(\mu),F\rangle
\qquad(F\in\C^n,\ \mu\in\Z^\ell).
\]
\end{lemma}

\begin{proof}
Put $L(\mu)_i=\varphi(e_i,\mu)$, $i=1,\ldots,n$. This is additive
in $\mu$, and linearity in the first argument gives
$\varphi(F,\mu)=\sum_iF_i\varphi(e_i,\mu)=\langle L(\mu),F\rangle$.
Uniqueness follows by taking $F=e_i$.
\end{proof}

Note that, since $\Z^\ell$ is a free abelian group,
every degree map $L$ is uniquely determined
by the images of its standard generators.
Equivalently, there exists a unique
matrix $\mathfrak{L}\in\C^{n\times\ell}$ such that
\[
L(\mu)=\mathfrak{L}\mu,\qquad \mu\in\Z^\ell.
\]

We call $\Z^\ell$ the \emph{index group}, $L$ the
\emph{degree map}, and $L(\mu)$ the \emph{exponent} of the index
$\mu$.  Elements of $L(\Z^\ell)$ are also called \emph{degrees.}  With $\varphi(F,\mu)=\langle L(\mu),F\rangle$, the bracket
\eqref{eq:GWbracket} reads
\[
[t^\mu\otimes F,t^\nu\otimes G]
=t^{\mu+\nu}\otimes B^L_{\mu,\nu}(F,G),
\]
where
\begin{equation}\label{eq:BL}
B^L_{\mu,\nu}(F,G)
=\langle L(\nu),F\rangle G
-\langle L(\mu),G\rangle F .
\end{equation}
Note that $B^L_{\nu,\mu}(G,F)
=-B^L_{\mu,\nu}(F,G)$.

An important feature of this construction
is that the coefficient of the bracket
depends on the indices $\mu$ and $\nu$
only through their exponents $L(\mu)$
and $L(\nu)$, whereas the homogeneous
component of the bracket is determined
by the index $\mu+\nu$.

\paragraph{Laurent vector fields.}

Recall that the classical Witt algebra
has basis
\[
E_m=x^{m+1}\partial_x,
\qquad m\in\Z,
\]
with Lie bracket
\be \label{oneDLB}
[E_m,E_k]=(k-m)E_{m+k}.
\ee 
It corresponds to the case
$\ell=n=1$ and $L=\mathrm{id}$.

Its natural multidimensional analogue
is obtained by taking $\ell=n$ and
$L=\mathrm{id}$, that is,
\[
\varphi(F,P)=\langle P,F\rangle,
\qquad P\in\Z^n,\quad F\in\C^n.
\]
In this case, the group algebra $\C[\Z^n]$ is identified with the
Laurent polynomial algebra $\C[x_1^{\pm1},\ldots,x_n^{\pm1}]$, and
under the correspondence
\[
t^P\otimes F\longmapsto(F\odot x)x^P
\]
the bracket \eqref{eq:GWbracket} becomes the usual Lie bracket of
Laurent polynomial vector fields.

Every Laurent polynomial vector field
can be uniquely represented as a \emph{finite}
sum
\be\label{sysFL} 
\sum_{P\in\Z^n}(F_P\odot x)x^P,
\qquad F_P\in\C^n.
\ee
Consequently, this correspondence is
a Lie algebra isomorphism of
$W(\Z^n,\C^n,\varphi)$ onto the Lie
algebra of all Laurent polynomial
vector fields.

\paragraph{Discrete Witt algebras.}
In the present paper, we introduce a generalization of generalized Witt algebras. Instead of the whole index group $\Z^\ell$, we allow
an arbitrary subset $S\subseteq\Z^\ell$ containing $0$.
Furthermore, instead of a fixed coefficient space $T=\C^n$, we
associate with each $\mu\in S$ a vector subspace
$W_\mu\subseteq\C^n$.


Let $S\subseteq\Z^\ell$ contain $0$. For each $\mu\in S$, choose a
vector subspace $W_\mu\subseteq\C^n$, and set $W_\mu=\{0\}$ for
$\mu\notin S$. 
For $\mu\in\Z^\ell$, $c\in \C$ and $F\in W_\mu$,
let $(F)_\mu$ denote a homogeneous
symbol of index $\mu$ 
with the vector space operations
\[
(F)_\mu+(G)_\mu=(F+G)_\mu,
\qquad
c(F)_\mu=(cF)_\mu .
\]
By convention, $(0)_\mu=0$ for all $\mu\in\Z^\ell$; in particular,
$(F)_\mu=0$ whenever $\mu\notin S$.

Set
\[
\A_\mu=\{(F)_\mu:F\in W_\mu\}
\]
and
\begin{equation}\label{eq:ASL}
\A_{S,L}^{\mathrm{fin}}=\bigoplus_{\mu\in S}\A_\mu .
\end{equation}
For a finite sum $F=\sum_{\mu\in S}(F_\mu)_\mu$, the element
$(F_\mu)_\mu$ denotes its homogeneous component of index  $\mu$,
whereas $F_\mu\in W_\mu$ denotes the coefficient vector. Thus
$\A_{S,L}^{\mathrm{fin}}$ is a graded vector space whose elements are
finite sums of homogeneous symbols.
As a graded vector space,
$\A_{S,L}^{\mathrm{fin}}$ depends
only on $S$ and the family of
coefficient spaces $(W_\mu)_{\mu\in S}$.
The degree map $L$ enters the
definition of the Lie bracket
introduced below.
When $\ell=n$ and
$L=\mathrm{id}$, we write $\A_S^{\mathrm{fin}}$, and index and
exponent coincide.

\subsection{Realizations}\label{sec:LB-realization}

\paragraph{Laurent polynomial vector fields.}
Let
\[
\mathcal L_n=\C[x_1^{\pm1},\ldots,x_n^{\pm1}]
\]
be the algebra of Laurent polynomials and
\[
\mathcal L_n^n=\{(f_1,\ldots,f_n):f_i\in\mathcal L_n,\ i=1,\ldots,n\}
\]
the vector space of Laurent polynomial vector fields. The derivation
algebra $\operatorname{Der}_{\C}(\mathcal L_n)$ consists of all
$\C$-linear derivations of $\mathcal L_n$. Every derivation $D$ is
uniquely determined by its values $f_i=D(x_i)$ on $x_1,\ldots,x_n$,
since $D(x_i^{-1})=-x_i^{-2}D(x_i)$ by the Leibniz rule; conversely,
every choice of $f_1,\ldots,f_n\in\mathcal L_n$ defines a derivation.
Consequently, $\operatorname{Der}_{\C}(\mathcal L_n)$ is the Lie
algebra of Laurent polynomial vector fields on the algebraic torus
$(\C^*)^n$, and, by the convention of
Section~\ref{sec:LBs1}, we identify it with $\mathcal L_n^n$, the
bracket on $\mathcal L_n^n$ being the commutator of derivations.

Since each $x_i$ is invertible in $\mathcal L_n$, every
$D\in\operatorname{Der}_{\C}(\mathcal L_n)$ can be written uniquely as
\be \label{vfD}
D=\sum_{P\in\Z^n}(F_P\odot x)x^P,
\ee
where $F_P\in\C^n$ and only finitely many $F_P$ are nonzero. 
Thus the representation \eqref{vfD} is the homogeneous decomposition of the derivation algebra of the Laurent polynomial ring.

\paragraph{Quasi-monomial vector fields.}
For a general degree map $L:\Z^\ell\to\C^n$, let
\[
\Lambda=L(\Z^\ell)\subseteq\C^n
\]
be its image, an additive subgroup of $\C^n$. Let $\C[\Lambda]$ be
the group algebra of $\Lambda$, with basis $x^c$, $c\in\Lambda$, and
multiplication $x^cx^d=x^{c+d}$. 

If $\Lambda\subseteq\Z^n$, then $\C[\Lambda]$ is a subalgebra of
$\mathcal L_n$; if, for example, $\Lambda\subseteq\frac12\Z^n$, then,
writing $x_i^{1/2}$ for new variables, $\C[\Lambda]$ is identified
with a subalgebra of the Laurent polynomials in
$x_1^{1/2},\ldots,x_n^{1/2}$ via $x^c\mapsto\prod_i(x_i^{1/2})^{2c_i}$.
 In order to
keep track of the indices, we introduce parameters
$a=(a_1,\ldots,a_\ell)$ and put
\[
\mathcal R_L=\C[a_1^{\pm1},\ldots,a_\ell^{\pm1}]\otimes_{\C}\C[\Lambda].
\]
This is a free module over $\C[a^{\pm1}]$ with basis $x^c$,
$c\in\Lambda$.

For $F\in\C^n$, let $D_F$ be the $\C[a^{\pm1}]$-linear map of
$\mathcal R_L$ defined by
\[
D_F(x^c)=\langle c,F\rangle\,x^c
\qquad(c\in\Lambda).
\]
The map $D_F$ is a derivation of $\mathcal R_L$; moreover,
$D_FD_G=D_GD_F$ for all $F,G\in\C^n$, because both operators are
diagonal in the basis $x^c$.

For $c\in\Lambda$, the product $x^cD_F$, defined by
$(x^cD_F)(g)=x^c\,D_F(g)$, is again a derivation of $\mathcal R_L$; it
acts on the basis by $x^d\mapsto\langle d,F\rangle\,x^{c+d}$. We
denote it by
\[
(F\odot x)x^c:=x^cD_F .
\]
This notation is consistent with the Laurent
case: if $\Lambda\subseteq\Z^n$, then $D_F$
is the restriction to $\C[\Lambda]$ of the
Euler derivation
\[
\sum_{i=1}^n F_i x_i\partial_{x_i}.
\]
Accordingly, $x^cD_F$ is the restriction
of the Laurent polynomial vector field
with components $F_ix_ix^c$, that is,
$(F\odot x)x^c$.

 In general, we call $(F\odot x)x^c$ a
\emph{quasi-monomial vector field}. For example, for $n=1$, $F=1$ and
$c=\tfrac12$, the derivation $(1\odot x)x^{1/2}$ maps $x^d$ to
$d\,x^{d+1/2}$ and corresponds to the equation $\dot x=x^{3/2}$.

The derivations of $\mathcal R_L$ that vanish on the parameters form
a Lie algebra, denoted $\operatorname{Der}_{\C[a^{\pm1}]}(\mathcal R_L)$,
under the commutator
\[
[D_1,D_2]=D_1\circ D_2-D_2\circ D_1 .
\]
For $\Lambda\subseteq\Z^n$ and parameter-free vector fields, this is
the bracket of Section~\ref{sec:LBs1}: if $X$ and $Y$ are identified
with derivations, then 
\be \label{XYbr}
[X,Y]= (DY)X-(DX)Y,
\ee 
where $DX$ denotes the Jacobian matrix of $X$.
In Lemma~\ref{lem:quasi-bracket} and in the rest of
the paper, the bracket of quasi-monomial vector fields is this
commutator.

\begin{lemma}\label{lem:quasi-bracket}
For $\mu,\nu\in\Z^\ell$ and $F,G\in\C^n$,
\[
\bigl[a^\mu(F\odot x)x^{L(\mu)},\,a^\nu(G\odot x)x^{L(\nu)}\bigr]
=a^{\mu+\nu}\bigl(B^L_{\mu,\nu}(F,G)\odot x\bigr)x^{L(\mu+\nu)},
\]
where $B^L_{\mu,\nu}$ is given by \eqref{eq:BL}.
\end{lemma}

\begin{proof}
Put $c=L(\mu)$ and $d=L(\nu)$. The parameters are constants for
$D_F$ and $D_G$, and $[D_F,D_G]=0$, so
\begin{align*}
[x^cD_F,x^dD_G] 
&= x^cD_F(x^d)D_G-x^dD_G(x^c)D_F \\
&= x^{c+d}\bigl(\langle d,F\rangle D_G-\langle c,G\rangle D_F\bigr) \\
&= x^{c+d}D_{B^L_{\mu,\nu}(F,G)} .
\end{align*}
Multiplying by $a^{\mu+\nu}$ and using $L(\mu+\nu)=c+d$ gives the
assertion.
\end{proof}

By Lemma~\ref{lem:quasi-bracket}, the correspondence
\[
t^\mu\otimes F\longmapsto a^\mu(F\odot x)x^{L(\mu)}
\]
is a homomorphism of Lie algebras from the generalized Witt algebra
$W(\Z^\ell,\C^n,\varphi)$ with $\varphi(F,\mu)=\langle L(\mu),F\rangle$
into $\operatorname{Der}_{\C[a^{\pm1}]}(\mathcal R_L)$.

\paragraph{The realization map.}
We define the linear \emph{realization map}
\[
\mathfrak T_L:\A_{S,L}^{\mathrm{fin}}\longrightarrow
\operatorname{Der}_{\C[a^{\pm1}]}(\mathcal R_L)
\]
by
\begin{equation}\label{eq:realization}
\mathfrak T_L\Bigl(\sum_{\mu\in S}(F_\mu)_\mu\Bigr)
=\sum_{\mu\in S}a^\mu(F_\mu\odot x)x^{L(\mu)} .
\end{equation}
In the case of a differential system with parameters, this is the
form in which the right-hand side appears in
\cite{PetekRomanovski2023}: the parameter monomial $a^\mu$ multiplies
the quasi-monomial vector field of exponent $L(\mu)$.

We shall use the following nondegeneracy condition:
\begin{itemize}
\item[(N)] $\Lambda$ spans $\C^n$ over $\C$.
\end{itemize}
For $L=\mathrm{id}$ it holds trivially. In terms of the generalized
Witt algebra, \textup{(N)} means that $\varphi(F,\cdot)=0$ implies
$F=0$; the other half of nondegeneracy, $\ker L=0$, is not assumed.

\begin{remark}
Condition \textup{(N)} also has a dynamical
interpretation. If it is violated, there exists
a nonzero vector $v\in\C^n$ such that
\[
\langle L(\mu),v\rangle=0
\qquad\text{for all }\mu\in\Z^\ell.
\]
Consequently, the diagonal linear vector field
$V(x)=v\odot x$ commutes with every
quasi-monomial vector field whose exponent
belongs to $\Lambda$.
Thus, in the context of differential equations,
the violation of \textup{(N)} implies the
existence of a common diagonal scaling symmetry
of the systems associated with the degree map $L$.
\end{remark}

\begin{proposition}\label{pro:TL-injective}
If \textup{(N)} holds, then $\mathfrak T_L$ is injective, and hence a
vector space isomorphism onto its image.
\end{proposition}

\begin{proof}
Suppose that $\sum_{\mu\in S}a^\mu(F_\mu\odot x)x^{L(\mu)}=0$, the sum
being finite. Applying this derivation to $x^c$, $c\in\Lambda$,
gives
\[
\sum_{\mu\in S}\langle c,F_\mu\rangle\,a^\mu x^{L(\mu)+c}=0 .
\]
Since the monomials $a^\mu$ are distinct for distinct $\mu$, and
$\mathcal R_L$ is free over $\C[a^{\pm1}]$ with basis $x^d$, every
coefficient vanishes: $\langle c,F_\mu\rangle=0$ for all $c\in\Lambda$
and all $\mu$. By \textup{(N)}, $F_\mu=0$ for all $\mu$.
\end{proof}

\begin{remark}\label{rem:drop-parameters}
If $L$ is injective on $S$, the parameters may be omitted: under
\textup{(N)}, the map
\[
\mathfrak T_L\Bigl(\sum_{\mu\in S}(F_\mu)_\mu\Bigr)
=\sum_{\mu\in S}(F_\mu\odot x)x^{L(\mu)}
\]
into the derivations of $\C[\Lambda]$ is already injective, because
distinct indices have distinct exponents. In particular, for
$\ell=n$ and $L=\mathrm{id}$ we obtain the map
\[
\mathfrak T:\A_S^{\mathrm{fin}}\longrightarrow
\operatorname{Der}_{\C}(\mathcal L_n)\cong\mathcal L_n^n,
\qquad
\mathfrak T\Bigl(\sum_{P\in S}(F_P)_P\Bigr)=\sum_{P\in S}(F_P\odot x)x^P,
\]
whose image of $(F)_P$ is the image of $t^P\otimes F$ under the
correspondence of Section~\ref{sec:LBs1}. Its injectivity can also be
seen directly: $\sum_P(F_P\odot x)x^P=x\odot\sum_PF_Px^P$ vanishes
only if all $F_P=0$.
If $L$ is not injective on $S$, the
parameters are generally needed to
ensure injectivity of the realization,
since distinct indices may correspond
to the same exponent.
Evaluation at $a=\mathbf 1$ preserves
the bracket of parameter-dependent
quasi-monomial vector fields.
However, it may identify contributions
with different indices and equal
exponents.
\end{remark}

We emphasize that $(F)_\mu$ is an abstract homogeneous symbol,
whereas $\mathfrak T_L((F)_\mu)$ is its realization as a
quasi-monomial vector field with parameters.

\subsection{A guiding example, part 1.}
\label{ex:guiding1}
In this example we illustrate the constructions introduced so far on
a concrete family of differential systems. The example is continued in Section~\ref{sec:guiding}, after
the Lie bracket has been introduced.

\smallskip
\emph{1. The system.}
Consider the system of two ordinary differential equations
\begin{equation}\label{ex}
\begin{aligned}
\dot x_1&=\phantom{-}x_1+a^{(1)}_{10}x_1^2+a^{(1)}_{01}x_1x_2
          +a^{(1)}_{-1,3}x_2^3,\\
\dot x_2&=-x_2+a^{(2)}_{10}x_1x_2+a^{(2)}_{01}x_2^2
          +a^{(2)}_{02}x_2^3 .
\end{aligned}
\end{equation}
Here $x_1=x_1(t)$ and $x_2=x_2(t)$ are unknown functions of the time
$t$, and $\dot x_k=dx_k/dt$. The six symbols $a^{(k)}_{\mathbf i}$
are \emph{parameters}. 
The upper index $k$ indicates the equation in which the parameter occurs; the
meaning of the lower index $\mathbf i$ is explained in step~2.

From the algebraic point of view, the right-hand side of \eqref{ex}
is simply a pair of polynomials $X=(X_1,X_2)$ in $x_1,x_2$ with
coefficients in the polynomial ring $\C[a]$ of the parameters. As in
Section~\ref{sec:LBs1}, we identify it with the derivation of
$\C[a][x_1,x_2]$ that maps $x_1$ to $X_1$ and $x_2$ to $X_2$ and is
zero on the parameters. Under this identification, the solutions of
\eqref{ex} play no role: all constructions below are algebraic
operations on $X$.

The linear part of \eqref{ex} is $\dot x_1=x_1$, $\dot x_2=-x_2$,
that is, $(\lambda\odot x)$ with $\lambda=(1,-1)$. The eigenvalues
$1$ and $-1$ of the linear part decide which terms can be removed by
a normal form transformation.

\smallskip
\emph{2. Bruno's form.}
Factoring $x_k$ out of the $k$-th equation, we can write \eqref{ex}
as
\[
\begin{aligned}
\dot x_1&=x_1\bigl(1+a^{(1)}_{10}x_1+a^{(1)}_{01}x_2
          +a^{(1)}_{-1,3}x_1^{-1}x_2^3\bigr),\\
\dot x_2&=x_2\bigl(-1+a^{(2)}_{10}x_1+a^{(2)}_{01}x_2
          +a^{(2)}_{02}x_2^2\bigr).
\end{aligned}
\]
Each parameter $a^{(k)}_{\mathbf i}$ now multiplies a monomial
$x^{\mathbf i}=x_1^{i_1}x_2^{i_2}$ inside the bracket of the $k$-th
equation; this explains the lower index. For example,
$a^{(1)}_{-1,3}$ multiplies $x_1^{-1}x_2^3$ in the first equation.
Negative exponents arise only in this way: the $k$-th entry of
$\mathbf i$ may equal $-1$, because the factor $x_k$ in front
compensates for it, while all other entries are nonnegative. In
other words, every multi-index $\mathbf i$ occurring in the $k$-th
equation lies in the set $\mathbf N_k$ of \eqref{BrSet}, and the
right-hand side is a polynomial although some exponents in the
brackets are negative.

In the notation \eqref{sysF}, the system reads
\[
\dot x=(\lambda\odot x)
+\sum_{\mathbf i}\bigl(F_{\mathbf i}\odot x\bigr)x^{\mathbf i},
\]
where, for instance, the term with $\mathbf i=(1,0)$ has the
coefficient vector $F_{(1,0)}=(a^{(1)}_{10},a^{(2)}_{10})$, and the
term with $\mathbf i=(-1,3)$ has
$F_{(-1,3)}=(a^{(1)}_{-1,3},0)=a^{(1)}_{-1,3}e_1$. 

The second coefficient vector is necessarily
a multiple of $e_1$: a nonzero second
component would produce the term
$x_2\cdot x_1^{-1}x_2^3$, which is not
a polynomial. This explains the restriction
on the coefficient spaces $W_P$ in
\eqref{WP}.

\smallskip
\emph{3. Parameters as indices.}
We now order the six parameters as
\[
a=(a_1,\ldots,a_6)
=\bigl(a^{(1)}_{10},\,a^{(1)}_{01},\,a^{(1)}_{-1,3},\,
a^{(2)}_{02},\,a^{(2)}_{10},\,a^{(2)}_{01}\bigr).
\]
A monomial in the parameters is then determined by its exponent
vector $\nu\in\mathbb N_0^6$:
\[
a^\nu=a_1^{\nu_1}a_2^{\nu_2}\cdots a_6^{\nu_6}.
\]
For instance, $a^{(1)}_{01}a^{(2)}_{10}=a_2a_5=a^{e_2+e_5}$. In the
language of Section~\ref{sec:LBs1}, the vectors $\nu$ are the
\emph{indices}, and $\Z^6$ is the index group; here $\ell=6$ is the
number of parameters and $n=2$ is the number of phase variables.

\smallskip
\emph{4. The degree map.}
Each parameter multiplies a definite monomial in Bruno's form, and,
by our choice of notation, the lower index of the parameter is the
exponent of this monomial. We collect these lower indices, in the
order of the parameters fixed in step~3, as the columns of the
$2\times6$ matrix
\[
\mathfrak L=
\begin{pmatrix}
1&0&-1&0&1&0\\
0&1&3&2&0&1
\end{pmatrix}.
\]
The degree map $L:\Z^6\to\Z^2$ is the linear map with matrix
$\mathfrak L$,
\begin{align*}
L(\nu)=\mathfrak L\,\nu
&=\nu_1\binom{1}{0}+\nu_2\binom{0}{1}+\nu_3\binom{-1}{3}
+\nu_4\binom{0}{2}+\nu_5\binom{1}{0}+\nu_6\binom{0}{1} \\
&=\binom{\nu_1-\nu_3+\nu_5}{\nu_2+3\nu_3+2\nu_4+\nu_6},
\end{align*}
where $\nu$ is regarded as a column vector.

Its meaning is the following. When the parameter monomial $a^\nu$
arises in a computation, for instance as a product of coefficients in
a change of variables, it is always accompanied by the phase monomial
$x^{L(\nu)}$ inside the bracket of Bruno's form. Thus $L(\nu)$ is the
\emph{exponent} belonging to the index $\nu$. In the terminology of
\cite[Definition~8.1]{MillerSturmfels2005}, $L$ is a degree map that
multigrades the parameter ring $\C[a]$ by $\Z^2$.

The image of $L$ on $\N_0^6$ is
\[
L(\N_0^6)=
\{(p,q)\in\Z\times\N_0:
p\ge-\lfloor q/3\rfloor\}.
\]
Indeed, if $L(\nu)=(p,q)$, then
$p\ge-\nu_3$ and $q\ge3\nu_3$,
which yields the stated inequality.
Conversely, if $p\ge0$, then
\[
L(p,q,0,0,0,0)=(p,q).
\]
If $p=-r<0$, the inequality gives
$q\ge3r$, and
\[
L(0,q-3r,r,0,0,0)=(p,q).
\]
 The image of the whole
index group is $\Lambda=L(\Z^6)=\Z^2$, so condition \textup{(N)}
holds, and $\mathfrak T_L$ is injective by
Proposition~\ref{pro:TL-injective}.

The essential point is that $L$ is \emph{not injective}. For example,
\[
L(\varepsilon_1+\varepsilon_2)=L(\varepsilon_2+\varepsilon_5)=L(\varepsilon_5+\varepsilon_6)=(1,1):
\]
the three different parameter monomials
$a^{(1)}_{10}a^{(1)}_{01}$, $a^{(1)}_{01}a^{(2)}_{10}$ and
$a^{(2)}_{10}a^{(2)}_{01}$ all accompany the same phase monomial
$x_1x_2$; in the matrix $\mathfrak L$ this is visible from the repeated
columns $(1,0)$ and $(0,1)$, which belong to parameters of different
equations. Working with indices rather than exponents keeps these
contributions apart.

On the other hand, every column of $\mathfrak L$ has coordinate sum
at least $1$, since every parameter multiplies a nonlinear term. Hence
$\|L(\nu)\|\ge|\nu|$ for $\nu\in\mathbb N_0^6$, only finitely many
indices share a given exponent, and $L(\nu)=0$ only for $\nu=0$.

\smallskip
\emph{5. The system as an element.}
Let
\[
S=\{\mu\in\mathbb N_0^6:\ L(\mu)\in\mathbf N\},
\]
and for $\mu\in S$ let $W_\mu$ be given by \eqref{WP} applied to the
exponent $L(\mu)$: $W_\mu=\C^2$ if $L(\mu)\in\mathbb N_0^2$, and
$W_\mu=\C e_k$ if the $k$-th entry of $L(\mu)$ equals $-1$. For
example, $L(\varepsilon_3)=(-1,3)$, so $W_{\varepsilon_3}=\C e_1$, in accordance with
step~2. The set $S$ is not closed under addition: $\varepsilon_3\in S$, but
$L(2\varepsilon_3)=(-2,6)\notin\mathbf N$, so $2\varepsilon_3\notin S$. These data define
the space $\A_{S,L}^{\mathrm{fin}}$; its Lie bracket is introduced in
the next subsection.

Each parameter multiplies one component only. Hence the right-hand
side of \eqref{ex} is the realization \eqref{eq:realization} of the
element
\[
\widehat X=(\lambda)_0+(e_1)_{\varepsilon_1}+(e_1)_{\varepsilon_2}+(e_1)_{\varepsilon_3}
+(e_2)_{\varepsilon_4}+(e_2)_{\varepsilon_5}+(e_2)_{\varepsilon_6}
\in\A_{S,L}^{\mathrm{fin}} .
\]
For example,
$\mathfrak T_L\bigl((e_1)_{\varepsilon_3}\bigr)
=a_3(e_1\odot x)x^{(-1,3)}=(a^{(1)}_{-1,3}x_2^3,\,0)$,
which is the last term of the first equation of \eqref{ex}. All
coefficient vectors of $\widehat X$ are numbers: the vector $e_k$ only
records that the term occurs in the $k$-th equation, while the
parameters are carried entirely by the indices.

\smallskip
\emph{Why the parameters are needed.}
The elements $(e_1)_{\varepsilon_1+\varepsilon_2}$ and $(e_1)_{\varepsilon_2+\varepsilon_5}$ are different,
since their indices differ, but they have the same exponent $(1,1)$.
Without parameters, both would be realized as $x_1^2x_2\,e_1$, and
their difference would be mapped to zero. With parameters, it is
mapped to $(a_1a_2-a_2a_5)\,x_1^2x_2\,e_1\neq0$, in accordance with
Proposition~\ref{pro:TL-injective}. Such elements appear as soon as
brackets are taken, as we shall see in Section~\ref{sec:guiding}.

\subsection{Two basic cases.}
In all our constructions, an element $(F)_\mu$ is realized as
$a^\mu(F\odot x)x^{L(\mu)}$. What differs from one application to
another is the meaning of the index $\mu$. Two cases will be used
throughout the paper.

\smallskip
\noindent\textup{(P)} \emph{An index gives  a monomial in the parameters.}
This is the situation of Example~\ref{ex:guiding1}. In this case we are given  a
\emph{polynomial system} whose coefficients are parameters
$a_{{\mathbf i}_1},\ldots,a_{{\mathbf i}_\ell}$. 
The degree map is the linear map
$L(\nu)=\mathfrak L\nu$, where $\mathfrak L\in\Z^{n\times\ell}$ is the
matrix whose $j$-th column is $P_j$. Thus $\mathfrak L$ is read off
from the subscripts of the parameters. An index $\mu\in\N_0^\ell$
stands for the parameter monomial $a^\mu$, and its degree
$L(\mu)=\mathfrak L\mu$ is the exponent of the phase monomial that
$a^\mu$ multiplies. Different parameter monomials may multiply the
same phase monomial, so $L$ is in general not injective, and the
parameters are needed to keep their contributions in $\mathfrak T_L$ 
apart. 

\smallskip
\noindent\textup{(F)} \emph{An index is an exponent \textup{(}degree\textup{)}.}
Here $\ell=n$ and $L=\mathrm{id}$, so the index $P\in S\subseteq\Z^n$
coincides with its degree $L(P)=P$, which is the exponent of a phase
monomial. The distinction between indices and degrees therefore
disappears, and no parameters are required: by
Remark~\ref{rem:drop-parameters}, the realization $\mathfrak T$ maps
$(F)_P$ to the Laurent vector field monomial  $(F\odot x)x^P$ (vector $F$ can be numerical vector or may contain a parameter but no relation of the parameter and the shape of the given system is assumed). 
For the Bruno set $S=\mathbf N$ with the spaces \eqref{WP}, the
realizations are exactly the polynomial vector fields vanishing at the
origin \textup{(}Subsection~\ref{sec:BW}\textup{)}, and, after passing to
formal series, the formal power series vector fields
\textup{(}Subsection~\ref{sec:formalBW}\textup{)}.

\smallskip
\noindent

Although the degree map in \textup{(F)}
is the identity, the interpretations of
\textup{(P)} and \textup{(F)} are different.
In \textup{(P)}, the matrix $\mathfrak L=I_n$
describes a specific family of systems in
which each parameter $a_j$ multiplies a
quadratic term $x_kx_j$ in one of the
equations. In \textup{(F)}, the identity
map expresses that indices and exponents
coincide.


\subsection{Lie bracket}\label{sec:LB-bracket}

In this subsection we introduce a Lie algebra structure on
$\A_{S,L}^{\mathrm{fin}}$.
For the Lie bracket of vector fields, we use the commutator of the
corresponding derivations. In particular, for Laurent vector fields $X$ and $Y$, this is $[X,Y]$ defined by \eqref{XYbr}.

\paragraph{Motivation.}
By Lemma~\ref{lem:quasi-bracket}, the bracket of two quasi-monomial
vector fields with parameters is again of this form:
\[
\bigl[a^\mu(F\odot x)x^{L(\mu)},\,a^\nu(G\odot x)x^{L(\nu)}\bigr]
=a^{\mu+\nu}\bigl(B^L_{\mu,\nu}(F,G)\odot x\bigr)x^{L(\mu+\nu)} ,
\]
with $B^L_{\mu,\nu}$ given by \eqref{eq:BL}. In particular, for
$\ell=n$ and $L=\mathrm{id}$, the bracket of the Laurent monomial
vector fields
\begin{equation}\label{eq:RS}
X(x)=(F\odot x)x^P,\qquad Y(x)=(G\odot x)x^Q,
\qquad P,Q\in\Z^n,\ F,G\in\C^n,
\end{equation}
is
\[
[X,Y](x)=\bigl(B_{P,Q}(F,G)\odot x\bigr)x^{P+Q},
\]
where
\begin{equation}\label{eq:BPQ}
B_{P,Q}(F,G)=\langle Q,F\rangle G-\langle P,G\rangle F .
\end{equation}
For $n=1$ and $F=G=1$, this gives $B_{m,k}(1,1)=k-m$, so the
elements $E_m=(1)_m$, realized as $x^{m+1}\partial_x$, satisfy \eqref{oneDLB}.
Thus \eqref{eq:BL} is a \emph{ direct
multidimensional and parameter dependent generalization of the
classical Witt bracket}.

The coefficient $B^L_{\mu,\nu}(F,G)$ defined by \eqref{eq:BL} is obtained from the indices,
the degree map, and the coefficient vectors by algebraic operations
alone. This motivates the following bracket on homogeneous symbols,
whose definition does not refer to differential operators.

\paragraph{The bracket.}
We make the following assumption on the coefficient spaces.
\begin{itemize}
\item[(H1)] \emph{Coefficient closure.} For all $\mu,\nu\in S$ with
$\mu+\nu\in S$,
\begin{equation}\label{Bpq}
B^L_{\mu,\nu}(W_\mu,W_\nu)\subseteq W_{\mu+\nu}.
\end{equation}
\end{itemize}
Under \textup{(H1)}, we define, for $\mu,\nu\in S$, $F\in W_\mu$ and
$G\in W_\nu$,
\begin{equation}\label{eq:bracket}
[(F)_\mu,(G)_\nu]=
\begin{cases}
\bigl(B^L_{\mu,\nu}(F,G)\bigr)_{\mu+\nu}, & \mu+\nu\in S,\\[2mm]
0, & \mu+\nu\notin S,
\end{cases}
\end{equation}
where $ B^L_{\mu,\nu}(F,G)$ is defined by \eqref{eq:BL},
and extend the bracket bilinearly to $\A_{S,L}^{\mathrm{fin}}$.
Assumption \textup{(H1)} guarantees that the right-hand side is an
element of $\A_{\mu+\nu}$. Since
$B^L_{\nu,\mu}(G,F)=-B^L_{\mu,\nu}(F,G)$ and the case distinction in
\eqref{eq:bracket} is symmetric in $\mu$ and $\nu$, the bracket is
skew-symmetric.

Notice that when $\mu+\nu\notin S$, the bracket is defined to be
zero even if $B^L_{\mu,\nu}(F,G)\ne0$. Consequently, the bracket
\eqref{eq:bracket} need not coincide with the bracket of the
corresponding vector fields, and the Jacobi identity is not
automatic. We therefore also consider the assumption
\begin{itemize}
\item[(H2)] \emph{Jacobi identity.} The bracket \eqref{eq:bracket}
satisfies the Jacobi identity on $\A_{S,L}^{\mathrm{fin}}$.
\end{itemize}

\begin{definition}\label{def:discrete-Witt}
Let $S\subseteq\Z^\ell$ contain $0$, let $L:\Z^\ell\to\C^n$ be a
degree map, and let $(W_\mu)_{\mu\in S}$ be a family of vector
subspaces of $\C^n$ satisfying \textup{(H1)} and \textup{(H2)}. The
Lie algebra $\A_{S,L}^{\mathrm{fin}}=\bigoplus_{\mu\in S}\A_\mu$,
equipped with the bracket \eqref{eq:bracket}, is called the
\emph{discrete Witt algebra} associated with $S$, $L$ and
$(W_\mu)_{\mu\in S}$.
\end{definition}

The name reflects the two ingredients of the construction. First, the
bracket is the generalized Witt bracket \eqref{eq:GWbracket} with the
pairing $\varphi(F,\mu)=\langle L(\mu),F\rangle$; for $\ell=1$,
$L=\mathrm{id}$, $S=\Z$ and $W_\mu=\C$, the elements $E_k=(1)_k$ satisfy
$[E_j,E_k]=(k-j)E_{j+k}$, so that $\A_{S,L}^{\mathrm{fin}}$ is the
classical Witt algebra. Second, the elements have a simple geometric
description: a homogeneous element $(F)_\mu$ is a point $\mu$ of the
lattice $\Z^\ell$ to which the vector $F\in W_\mu\subseteq\C^n$ is
attached, and a general element is a finite collection of lattice
points of $S$, each carrying such a vector. The bracket of two
homogeneous elements attaches the vector $B^L_{\mu,\nu}(F,G)$ to the
point $\mu+\nu$, and it vanishes if this point does not belong to $S$.
Thus the elements live on the discrete set $S$ of lattice points,
which, unlike in the generalized Witt algebras of
\cite{Kawamoto1986,DjokovicZhao1998}, need not be a group or a monoid;
we call the algebras \emph{discrete} to emphasize this.

\paragraph{Relation to generalized Witt algebras.}
The coefficient $B^L_{\mu,\nu}(F,G)$ is the one appearing in the
generalized Witt bracket \eqref{eq:GWbracket} with
$\varphi(F,\mu)=\langle L(\mu),F\rangle$. The construction of
$\A_{S,L}^{\mathrm{fin}}$ is more general than
$W(\Z^\ell,\C^n,\varphi)$: the index set $S$ need not be additive,
the coefficient spaces $W_\mu$ depend on $\mu$, and brackets of
index  $\mu+\nu\notin S$ are set to zero. For general choices this
truncation is essential (see Example~\ref{ex:truncated-not-realized}).
However, a suitable choice of the spaces $W_\mu$ can make
$B^L_{\mu,\nu}(F,G)$ vanish automatically whenever $\mu+\nu\notin S$;
this is the case for additive monoids and for the Bruno set, as shown
in the next subsections. The following proposition shows that
this cancellation property is equivalent
to bracket preservation by the natural
embedding into the generalized Witt algebra.
In particular, it implies the Jacobi identity.

Consider the linear map
\[
\iota:\A_{S,L}^{\mathrm{fin}}\longrightarrow W(\Z^\ell,\C^n,\varphi),
\qquad
\iota\bigl((F)_\mu\bigr)=t^\mu\otimes F .
\]
It is injective, since it maps $\A_\mu$ injectively into the homogeneous component of degree $\mu$ of $W(\Z^\ell,\C^n,\varphi)$
\textup{(}with respect to its $\Z^\ell$-grading\textup{).}

\begin{proposition}\label{pro:embedding}
Assume \textup{(H1)}. Then $\iota$ preserves brackets, that is,
\[
\iota([U,V])=[\iota(U),\iota(V)]
\qquad(U,V\in\A_{S,L}^{\mathrm{fin}}),
\]
if and only if the following cancellation condition holds:
\begin{itemize}
\item[(C)] $B^L_{\mu,\nu}(F,G)=0$ for all $\mu,\nu\in S$ with
$\mu+\nu\notin S$ and all $F\in W_\mu$, $G\in W_\nu$.
\end{itemize}
In this case \textup{(H2)} holds, and $\A_{S,L}^{\mathrm{fin}}$ is a
discrete Witt algebra isomorphic, via $\iota$, to a Lie subalgebra of
the generalized Witt algebra $W(\Z^\ell,\C^n,\varphi)$.
\end{proposition}

\begin{proof}
For $\mu,\nu\in S$, $F\in W_\mu$ and $G\in W_\nu$, the bracket
\eqref{eq:GWbracket} gives
\[
[\iota((F)_\mu),\iota((G)_\nu)]
=t^{\mu+\nu}\otimes B^L_{\mu,\nu}(F,G).
\]
If $\mu+\nu\in S$, the right-hand side equals
$\iota([(F)_\mu,(G)_\nu])$ by \eqref{eq:bracket} and \textup{(H1)}.
If $\mu+\nu\notin S$, then $[(F)_\mu,(G)_\nu]=0$, whereas
$t^{\mu+\nu}\otimes B^L_{\mu,\nu}(F,G)$ vanishes if and only if
$B^L_{\mu,\nu}(F,G)=0$. This proves the equivalence for homogeneous
elements, and hence, by bilinearity, for all elements.

Assume now \textup{(C)}. For $U,V,X\in\A_{S,L}^{\mathrm{fin}}$,
bracket preservation gives
\[
\iota\bigl([[U,V],X]+[[V,X],U]+[[X,U],V]\bigr)
=[[\iota U,\iota V],\iota X]+[[\iota V,\iota X],\iota U]
+[[\iota X,\iota U],\iota V]=0,
\]
by the Jacobi identity in $W(\Z^\ell,\C^n,\varphi)$. Since $\iota$
is injective, the bracket \eqref{eq:bracket} satisfies the Jacobi
identity. The remaining assertions follow from injectivity and
bracket preservation.
\end{proof}

\begin{corollary}\label{pro:realization}
Assume \textup{(H1)} and \textup{(N)}. Then the realization map
$\mathfrak T_L$ preserves brackets if and only if \textup{(C)} holds.
In this case, $\mathfrak T_L$ is a Lie algebra isomorphism of
$\A_{S,L}^{\mathrm{fin}}$ onto its image in
$\operatorname{Der}_{\C[a^{\pm1}]}(\mathcal R_L)$.
\end{corollary}

\begin{proof}
We have $\mathfrak T_L=\rho\circ\iota$, where
$\rho(t^\mu\otimes F)=a^\mu(F\odot x)x^{L(\mu)}$ is a Lie algebra
homomorphism by Lemma~\ref{lem:quasi-bracket}. Under \textup{(N)},
$\rho$ is injective by the argument of the proof of
Proposition~\ref{pro:TL-injective}. Hence $\mathfrak T_L$ preserves
brackets if and only if $\iota$ does, and the assertion follows from
Proposition~\ref{pro:embedding} and
Proposition~\ref{pro:TL-injective}.
\end{proof}

For $\ell=n$ and $L=\mathrm{id}$, Corollary~\ref{pro:realization}
states that $\mathfrak T$ \emph{identifies $\A_S^{\mathrm{fin}}$ with a Lie
subalgebra of Laurent polynomial vector fields vanishing at the origin precisely when
\textup{(C)} holds}.

\begin{remark}\label{rem:H1-cases}
If $S$ is an additive monoid, then $\mu+\nu\in S$ for all
$\mu,\nu\in S$, so \textup{(C)} is vacuous, and \textup{(H1)} alone
implies \textup{(H2)}. For the Bruno set, which is not additive for
$n\ge2$, condition \textup{(C)} will be verified in
Lemma~\ref{lem:defBW}, and in the parameter-indexed setting in
Lemma~\ref{lem:defBWL}. On the other hand, \textup{(H1)} and
\textup{(H2)} also allow discrete Witt algebras for which
\textup{(C)} fails. 
For such algebras the natural embedding
$\iota$ does not preserve brackets, and
neither does the realization $\mathfrak T_L$
if \textup{(N)} holds.
The Jacobi identity then requires a
separate justification, as in the
following example.
\end{remark}

\begin{example}[A truncated algebra whose natural
realization does not preserve brackets]
\label{ex:truncated-not-realized}
Let $n=\ell=1$, $L=\mathrm{id}$, $S=\{0,1,2\}$, $W_p=\C$, and put
$E_p=(1)_p$. Then $B_{p,q}(1,1)=q-p$, and \eqref{eq:bracket} reads
$[E_p,E_q]=(q-p)E_{p+q}$ if $p+q\le2$, and $[E_p,E_q]=0$ otherwise.
This is a Lie algebra: it is the quotient of the nonnegative part
$\operatorname{span}\{E_j:j\ge0\}$ of the Witt algebra by the ideal
spanned by the $E_j$ with $j\ge3$. Hence \textup{(H1)} and
\textup{(H2)} hold. Nevertheless $[E_1,E_2]=0$, whereas
\[
[\mathfrak T(E_1),\mathfrak T(E_2)]=[x^2,x^3]=x^4\ne0,
\]
that is, $B_{1,2}(1,1)=1\ne0$ although $1+2\notin S$. Thus the
injective linear realization does not preserve brackets, and the
algebra is not isomorphic via $\iota$ to a subalgebra of the Witt
algebra. This example distinguishes abstract truncation from Lie
subalgebras of Laurent vector fields.
\end{example}

\subsection{The guiding example continued}\label{sec:guiding}

We return to system \eqref{ex} and to the element $\widehat X$ of
Subsection~\ref{ex:guiding1}, now using the Lie bracket of
Section~\ref{sec:LB-bracket}.

\emph{6. A bracket computed in two ways.}
Recall that the Lie bracket of two
vector fields $X,Y$ is  computed by \eqref{XYbr}.
Take
\[
X=\mathfrak T_L\bigl((e_1)_{\varepsilon_2}\bigr)=(a_2x_1x_2,\ 0),
\qquad
Y=\mathfrak T_L\bigl((e_2)_{\varepsilon_5}\bigr)=(0,\ a_5x_1x_2).
\]
Differentiating, we find 
\[
[X,Y]=a_2a_5\,(-x_1^2x_2,\ x_1x_2^2).
\]
In the discrete Witt algebra no differentiation is needed. Since
$L(\varepsilon_2)=(0,1)$ and $L(\varepsilon_5)=(1,0)$, formula \eqref{eq:BL} gives
\[
B^L_{\varepsilon_2,\varepsilon_5}(e_1,e_2)
=\langle(1,0),e_1\rangle e_2-\langle(0,1),e_2\rangle e_1
=e_2-e_1,
\]
and therefore
\[
[(e_1)_{e_2},(e_2)_{e_5}]=(e_2-e_1)_{e_2+e_5}.
\]
Its realization is
$a^{e_2+e_5}\bigl((e_2-e_1)\odot x\bigr)x^{(1,1)}
=a_2a_5(-x_1^2x_2,\ x_1x_2^2)$, in agreement with the direct
computation, as guaranteed by Lemma~\ref{lem:quasi-bracket}. The
computation in the discrete Lie algebra only adds the indices, reads
off the exponents $L(\varepsilon_2)$ and $L(\varepsilon_5)$, and evaluates the two
pairings $\langle L(\varepsilon_5),e_1\rangle$ and $\langle L(\varepsilon_2),e_2\rangle$.

\emph{7. Three pictures of the same object.}
Let us return to the realization map
\eqref{eq:realization}. Since each index
$\mu$ is attached to exactly one 
monomial  $a^\mu$ 
evaluating the
realization
\[
\Theta=
\sum_\mu a^\mu(\theta_\mu\odot x)x^{L(\mu)}
\]
at $x=\mathbf 1=(1,\ldots,1)$ yields
\[
\hat\theta
=
\Theta\big|_{x=\mathbf 1}
=
\sum_\mu\theta_\mu a^\mu.
\]
The coefficient vectors $\theta_\mu$
can be recovered uniquely from this
expression, and hence so can the abstract
element
\[
\mathfrak T_L^{-1}(\Theta)
=
\sum_\mu(\theta_\mu)_\mu.
\]
Thus evaluation at $x=\mathbf 1$ provides
a convenient way of recovering the
abstract element from its realization.

In the parameter-indexed setting
$S\subseteq\N_0^\ell$,  $\hat\theta$
is a vector of $n$ polynomials, or, after
passing to the corresponding completion,
formal power series in the parameters alone.
 In \cite{PetekRomanovski2023} such vectors
are called generalized vector fields, the space they form is denoted
by $\mathcal A$, and the map
\be \label{tha}
\sum_\mu\theta_\mu a^\mu\longmapsto
\sum_\mu(\theta_\mu\odot x)\,a^\mu x^{L(\mu)}
\ee
(denoted $\mathfrak T$ there) is the isomorphism onto
the space of vector fields with parameters. Thus the same object
appears in three equivalent forms:
 $\sum_\mu(\theta_\mu)_\mu$ (\emph{discrete Witt algebra}), $\sum_\mu a^\mu(\theta_\mu\odot x)x^{L(\mu)}$ (\emph{phase space}), and $\sum_\mu\theta_\mu a^\mu$ (\emph{parameter space}).

The first form keeps the indices as formal labels, the second
attaches to each index a parameter monomial and a phase monomial,
and the third keeps only the parameter monomial. The passage from
the second form to the third is the substitution $x=\mathbf 1$, and
its inverse is the map 
above. For
system \eqref{ex}, the right-hand side becomes
\[
\hat\theta=\bigl(1+a_1+a_2+a_3,\ -1+a_4+a_5+a_6\bigr).
\]
\begin{remark}
    Isomorphism \eqref{tha} exhibits the duality between the space of parameters of a vector field and the phase space studied in more details in \cite{PetekRomanovskiQTDS} and \cite{PetekRomanovski2026}.
\end{remark}
At first sight, setting
$x=\mathbf 1$ seems to lose information. It does not, because the
exponents can be recovered from the parameter monomials by the degree
map.


In the next subsections, we study two important classes of discrete
Witt algebras: those associated with pointed additive monoids and
those associated with the Bruno set $\mathbf N$.

\subsection{Monoidal generalized Witt algebras}\label{sec:MGW}

Let $S\subseteq\Z^\ell$ be an additive submonoid, let
$L:\Z^\ell\to\C^n$ be a degree map, and let $(W_\mu)_{\mu\in S}$ be
a family of \emph{compatible} coefficient spaces, that is, vector
subspaces of $\C^n$ satisfying, for $\mu,\nu\in S$,
\[
B^L_{\mu,\nu}(W_\mu,W_\nu)\subseteq W_{\mu+\nu}.
\]
Since $S$ is closed under addition, the cancellation condition
\textup{(C)} is vacuous. Hence, by Proposition~\ref{pro:embedding},
the bracket \eqref{eq:bracket} satisfies \textup{(H2)}, and
$\A_{S,L}^{\mathrm{fin}}$ is isomorphic, via $\iota$, to a Lie
subalgebra of the generalized Witt algebra
$W(\Z^\ell,\C^n,\varphi)$. If, moreover, \textup{(N)} holds, then by
Corollary~\ref{pro:realization} the realization map $\mathfrak T_L$
identifies $\A_{S,L}^{\mathrm{fin}}$ with a Lie algebra of
quasi-monomial vector fields with parameters; for $L=\mathrm{id}$,
with a Lie subalgebra of Laurent polynomial vector fields.

\begin{definition}\label{def:MGW}
A discrete Witt algebra associated with an additive submonoid
$S\subseteq\Z^\ell$, a degree map $L$, and compatible coefficient
spaces $(W_\mu)_{\mu\in S}$ is called a \emph{monoidal generalized
Witt algebra}, abbreviated as an MGW-algebra.
\end{definition}

\begin{remark}\label{rem:constant-W}
Compatibility is easy to achieve. Since
$B^L_{\mu,\nu}(F,G)=\langle L(\nu),F\rangle G-\langle L(\mu),G\rangle F$
is a linear combination of $F$ and $G$, every \emph{constant} choice
$W_\mu=T$, $\mu\in S$, where $T\subseteq\C^n$ is a fixed subspace, is
compatible. In particular, for every additive submonoid $S$ and every
degree map $L$, the choice $W_\mu=\C^n$ yields an MGW-algebra. Taking
$S=\Z^\ell$ and $W_\mu=\C^n$ gives the generalized Witt algebra
$W(\Z^\ell,\C^n,\varphi)$ itself. 
For nonadditive index sets, constant
coefficient spaces do not in general
guarantee condition \textup{(C)}.
In particular, the realization of the
Bruno set as the algebra of all polynomial
vector fields vanishing at the origin
requires degree-dependent coefficient
spaces.
\end{remark}

For example, for $S=\mathbb N_0^n$, $L=\mathrm{id}$ and $W_P=\C^n$, the
realization consists of the polynomial vector fields of the form
$x\odot f(x)$ with polynomial $f$. Formal and analytic vector fields of
this form, called logarithmic or Lotka-Volterra vector fields, are studied in \cite{MVP}, where the bracket
is computed by formula \eqref{eq:BPQ}.

\begin{example}\label{ex:parameterMGW}
Let $L:\Z^6\to\Z^2$ be the degree map of Subsection \ref{ex:guiding1},
\[
L(\nu)=(\nu_1-\nu_3+\nu_5,\ \nu_2+3\nu_3+2\nu_4+\nu_6),
\]
let $S=\mathbb N_0^6$, and let 
\be \label{Wmu} W_\mu=\C^2 \ \text {for all}\ \mu\in S.
\ee 
By
Remark~\ref{rem:constant-W}, this is an MGW-algebra, and since
$L(\Z^6)=\Z^2$, condition \textup{(N)} holds. Its realization
consists of the vector fields
\[
\sum_{\mu\in\mathbb N_0^6}a^\mu(F_\mu\odot x)x^{L(\mu)},
\qquad F_\mu\in\C^2,
\]
with finitely many nonzero $F_\mu$. Here $L$ is not injective, so
the parameters are essential (Remark~\ref{rem:drop-parameters}).

This algebra contains the algebra of the guiding example (Section \ref{sec:guiding}) as a
subspace, but its elements need not be polynomial vector fields.
For instance,
\[
\mathfrak T_L\bigl((e_2)_{\varepsilon_3}\bigr)
=a_3(e_2\odot x)x^{(-1,3)}=\bigl(0,\ a_3x_1^{-1}x_2^4\bigr).
\]
In the guiding example this term is
excluded by the choice $W_{e_3}=\C e_1$
which is different from the setting \eqref{Wmu}.

\end{example}

\subsection{Bruno--Witt algebras and quasi-polynomial vector fields}
\label{sec:BW}

For a nonadditive index set $S$, condition \textup{(C)} must be
verified separately, and without it the realization map need not
preserve the bracket (Example~\ref{ex:truncated-not-realized}). In
this subsection we show that the Bruno set $\mathbf N$, defined by
\eqref{BrSet}, together with its natural coefficient spaces
\eqref{WP}, satisfies \textup{(C)}, both for $L=\mathrm{id}$ and for
an arbitrary integral degree map.

\paragraph{Order.}
For $P=(p_1,\ldots,p_n)\in\Z^n$ let $\|P\|=p_1+\cdots+p_n$. This is a
signed coordinate sum, not a norm. Its restriction to $\mathbf N$ is
nonnegative; for $P\in\mathbf N$ we call
$\operatorname{ord}(P)=\|P\|$ the \emph{order} of $P$. A nonzero
vector field $(F\odot x)x^P$ with $P\in\mathbf N$ and $F\in W_P$ is a
homogeneous polynomial vector field of ordinary degree
$\operatorname{ord}(P)+1$.

\paragraph{The cancellation lemma.}
For $\ell=n$ and $L=\mathrm{id}$ we take $S=\mathbf N$ and define
$W_P$ by \eqref{WP}. The resulting space $\A_{\mathbf N}^{\mathrm{fin}}$
is the Bruno vector space $\mathcal B$ of \eqref{Bvs}.

\begin{lemma}\label{lem:defBW}
Let $P,Q\in\mathbf N$, $F\in W_P$ and $G\in W_Q$, and set
$H=B_{P,Q}(F,G)$. Then
\[
\begin{cases}
H\in W_{P+Q}, & P+Q\in\mathbf N,\\
H=0, & P+Q\notin\mathbf N.
\end{cases}
\]
\end{lemma}

\begin{proof}
Put $R=P+Q$, so that $H=\langle Q,F\rangle G-\langle P,G\rangle F$.
Each of $P$ and $Q$ has at most one entry equal to $-1$, and all
other entries are nonnegative; moreover $\|R\|=\|P\|+\|Q\|\ge0$.

\emph{Case 1: $R\in\mathbf N$.} If $R\in\mathbb N_0^n$, then
$W_R=\C^n$ and there is nothing to prove. Otherwise $r_k=-1$ for a
unique $k$; then one of $p_k,q_k$ equals $-1$ and the other equals
$0$. By skew-symmetry we may assume $p_k=-1$ and $q_k=0$. Then
$F=F_ke_k$, so $\langle Q,F\rangle=q_kF_k=0$ and
$H=-\langle P,G\rangle F_ke_k\in\C e_k=W_R$.

If $R\notin\mathbf N$, then either $r_i=-2$ for some $i$, or
$r_i=r_j=-1$ for some $i\ne j$.

\emph{Case 2: $r_i=-2$.} Then $p_i=q_i=-1$, so $W_P=W_Q=\C e_i$,
$F=F_ie_i$ and $G=G_ie_i$, and
$H=(q_i-p_i)F_iG_ie_i=0$.

\emph{Case 3: $r_i=r_j=-1$ with $i\ne j$.} By skew-symmetry we may
assume $p_i=q_j=-1$ and $p_j=q_i=0$. Then $F=F_ie_i$ and $G=G_je_j$,
and $H=q_iF_iG_je_j-p_jG_jF_ie_i=0$.
\end{proof}

Now let $L:\Z^\ell\to\Z^n$ be an integral degree map. We put
\begin{equation}\label{eq:SL-Bruno}
S_L=\{\mu\in\mathbb N_0^\ell:\ L(\mu)\in\mathbf N\},
\qquad
W_\mu=W_{L(\mu)}\quad(\mu\in S_L),
\end{equation}
that is, $W_\mu=\C^n$ if $L(\mu)\in\mathbb N_0^n$, and $W_\mu=\C e_k$
if the $k$-th entry of $L(\mu)$ equals $-1$. The set $S_L$ is in
general not closed under addition.

\begin{lemma}\label{lem:defBWL}
Let $\mu,\nu\in S_L$, $F\in W_\mu$ and $G\in W_\nu$. Then
$B^L_{\mu,\nu}(F,G)\in W_{\mu+\nu}$ if $\mu+\nu\in S_L$, and
$B^L_{\mu,\nu}(F,G)=0$ otherwise.
\end{lemma}

\begin{proof}
Since $\mu+\nu\in\mathbb N_0^\ell$, we have $\mu+\nu\in S_L$ if and
only if $L(\mu)+L(\nu)\in\mathbf N$. Moreover,
$B^L_{\mu,\nu}(F,G)=B_{L(\mu),L(\nu)}(F,G)$, and $W_\mu$, $W_\nu$ are
the coefficient spaces of the exponents $L(\mu)$, $L(\nu)$. The
assertion is therefore Lemma~\ref{lem:defBW} applied to $P=L(\mu)$
and $Q=L(\nu)$.
\end{proof}

\paragraph{Bruno--Witt algebras.}

By Lemmas~\ref{lem:defBW} and~\ref{lem:defBWL},
conditions \textup{(H1)} and \textup{(C)}
hold for the corresponding coefficient
spaces. Hence, by Proposition~\ref{pro:embedding},
the resulting algebras satisfy \textup{(H2)}.

Moreover, since the truncation in
\eqref{eq:bracket} never removes a nonzero
term, the bracket can be written simply as
\begin{equation}\label{eq:brBW}
[(F)_\mu,(G)_\nu]
=
\bigl(B^L_{\mu,\nu}(F,G)\bigr)_{\mu+\nu},
\end{equation}
where $(0)_{\mu+\nu}=0$ also when
$\mu+\nu\notin S_L$.

\begin{definition}\label{def:BW}
The discrete Witt algebra
\[
\mathcal B=\A_{\mathbf N}^{\mathrm{fin}},
\]
with coefficient spaces given by
\eqref{WP}, is called the
\emph{polynomial Bruno--Witt algebra}.

For an integral degree map
$L:\Z^\ell\to\Z^n$, the discrete Witt algebra
\begin{equation}\label{eq:BLa}
\mathcal B_L=\A_{S_L,L}^{\mathrm{fin}},
\end{equation}
with $S_L$ and $W_\mu$ given by
\eqref{eq:SL-Bruno}, is called the
\emph{Bruno--Witt algebra} of the degree map $L$.
\end{definition}

To describe the realization, recall that $L$ multigrades the
parameter ring $\C[a]=\C[a_1,\ldots,a_\ell]$ by $\Z^n$
\cite[Definition~8.1]{MillerSturmfels2005}: for $P\in\Z^n$, let
\[
\C[a]_P=\operatorname{span}\{a^\mu:\ \mu\in\mathbb N_0^\ell,\ L(\mu)=P\}
\]
be the space of $L$-homogeneous polynomials of degree $P$.

\begin{proposition}\label{pro:BW}
The polynomial Bruno--Witt algebra
$\mathcal B$ and the 
Bruno--Witt algebra $\mathcal B_L$
are isomorphic, via their respective
embeddings $\iota$, to Lie subalgebras
of the corresponding generalized Witt
algebras.

The realization map $\mathfrak T$ is
a Lie algebra isomorphism of $\mathcal B$
onto the Lie algebra of all polynomial
vector fields vanishing at the origin.

If $L$ satisfies \textup{(N)}, then
$\mathfrak T_L$ is a Lie algebra isomorphism
of $\mathcal B_L$ onto the Lie algebra
of polynomial vector fields
\[
\sum_{P\in\mathbf N}
\bigl(F_P(a)\odot x\bigr)x^P,
\qquad
F_P(a)\in W_P\otimes\C[a]_P,
\]
with finitely many nonzero terms.
\end{proposition}
\begin{proof}
The first assertion follows from
Lemmas~\ref{lem:defBW} and~\ref{lem:defBWL}
and Proposition~\ref{pro:embedding}.

For the polynomial Bruno--Witt algebra
$\mathcal B$, Corollary~\ref{pro:realization}
implies that $\mathfrak T$ is a Lie algebra
isomorphism onto its image, which consists
of polynomial vector fields vanishing at
the origin.
For every $K\in\mathbb N_0^n$ with $\|K\|\ge1$
and every $i\in\{1,\ldots,n\}$, we have
$K-e_i\in\mathbf N$ and $e_i\in W_{K-e_i}$.
Since
\[
\mathfrak T\bigl((e_i)_{K-e_i}\bigr)=x^Ke_i,
\]
every polynomial vector field vanishing
at the origin lies in the image of
$\mathfrak T$.

If $L$ satisfies \textup{(N)}, then
Corollary~\ref{pro:realization} implies
that $\mathfrak T_L$ is a Lie algebra
isomorphism onto its image.
Grouping the terms of
\[
\mathfrak T_L\Bigl(\sum_\mu(F_\mu)_\mu\Bigr)
=\sum_\mu a^\mu(F_\mu\odot x)x^{L(\mu)}
\]
according to the exponent $P=L(\mu)$ gives
\[
\sum_{P\in\mathbf N}
\bigl(F_P(a)\odot x\bigr)x^P,
\]
where
\[
F_P(a)=\sum_{L(\mu)=P}F_\mu a^\mu
\in W_P\otimes\C[a]_P.
\]
Conversely, expanding each
$F_P(a)\in W_P\otimes\C[a]_P$ in parameter
monomials shows that every such vector
field belongs to the image of
$\mathfrak T_L$.
\end{proof}
\begin{remark}\label{rem:forget-parameters}
The map $\pi:\mathcal B_L\to\mathcal B$, $\pi\bigl((F)_\mu\bigr)=(F)_{L(\mu)}$,
which replaces a parameter monomial by the exponent of the phase
monomial it multiplies, is a Lie algebra homomorphism, since
$B^L_{\mu,\nu}$ depends only on $L(\mu)$ and $L(\nu)$, and
$\mu+\nu\in S_L$ if and only if $L(\mu)+L(\nu)\in\mathbf N$. On
realizations it is the substitution $a=\mathbf 1$; evaluation at other
parameter values is treated in Corollary~\ref{cor:family-NF}.
\end{remark}

The algebra of the guiding example (Subsection~\ref{sec:guiding}) is the
Bruno--Witt algebra $\mathcal B_L$ with $n=2$, $\ell=6$ and the
degree map $L(\nu)=\mathfrak L\nu$ of step~4; the set $S$ and the
coefficient spaces of step~5 are $S_L$ and \eqref{eq:SL-Bruno}.
For instance, the indices
$\mu=\varepsilon_3$ and
$\nu=\varepsilon_3+\varepsilon_2$
belong to $S_L$, since
\[
L(\mu)=(-1,3),\qquad L(\nu)=(-1,4).
\]
However,
$
L(\mu+\nu)=(-2,7)\notin\mathbf N,
$
so $\mu+\nu\notin S_L$.
Since $W_\mu=W_\nu=\C e_1$, we obtain
\[
B^L_{\mu,\nu}(e_1,e_1)
=(-1)e_1-(-1)e_1=0,
\]
in agreement with Lemma~\ref{lem:defBWL}.

\begin{remark}\label{rem:AGL}

The homogeneous derivations studied by Arzhantsev et al. 
\cite{Arzhanetal2025} are of two types:
$\nabla_i^a=x^ae_i$, with
$a\in\mathbb N_0^n$ and $a_i=0$, and
$\Delta_\beta^p=(\beta\odot x)x^p$,
with $p\in\mathbb N_0^n$.
Except for the constant fields
$\nabla_i^0=e_i$, these derivations are
realizations of homogeneous elements
of the polynomial Bruno--Witt algebra:
\[
\nabla_i^a=\mathfrak T\bigl((e_i)_{a-e_i}\bigr),
\qquad a\ne0,
\]
and
\[
\Delta_\beta^p=\mathfrak T\bigl((\beta)_p\bigr).
\]
Their homogeneous components correspond exactly to the
coefficient spaces \eqref{WP}: $\C e_i$ at a degree with $i$-th entry
$-1$, and $\C^n$ at a degree in $\mathbb N_0^n$. Their ambient
algebra also contains the constant fields $e_i$, of degree $-e_i$,
which are excluded from $\mathbf N$ by the condition $\|P\|\ge0$. The
finite-dimensionality criteria of \cite{Arzhanetal2025} concern
generators of type~I and generators of type~II separately; for mixed
generating sets they give only necessary conditions, and the general
problem is left open there. These criteria can be applied to verify
the hypothesis of Proposition~\ref{prop:finite-closure-polynomial-NF} below.
\end{remark}

\begin{remark}\label{rem:order-zero}
For $L=\mathrm{id}$, the order-zero space is
\[
\mathcal B^{(0)}=\bigoplus_{\substack{P\in\mathbf N\\
\operatorname{ord}(P)=0}}\A_P .
\]
Its degrees are $0$ and $e_j-e_i$ with $i\ne j$. The former
represent the diagonal linear fields $(F\odot x)$; the latter
represent the fields $x_je_i$. Thus $\mathcal B^{(0)}$ represents all
linear fields, whereas the single component $\A_0$ represents only
the diagonal ones. 
\end{remark}

\begin{remark}\label{rem:simplicity}
The generalized Witt algebras of \cite{DjokovicZhao1998} are simple
under suitable nondegeneracy assumptions on the pairing, and the
Laurent and polynomial derivation algebras considered in
\cite{Arzhanetal2025} are simple as well. 
In contrast, the polynomial Bruno--Witt
algebra $\mathcal B$ is not simple:
since the order is additive, the components
of positive order form a nonzero proper ideal
\[
\mathcal B_{\ge1}
=
\bigoplus_{\substack{P\in\mathbf N\\
\operatorname{ord}(P)\ge1}}\A_P.
\]
Simplicity of
an ambient algebra must therefore be distinguished from simplicity of
the subalgebras relevant for normal forms.
\end{remark}

\paragraph{Quasi-polynomial vector fields.}
If the degree map $L$ is not integral,
the realizations need not be polynomial
or Laurent polynomial vector fields.
Nevertheless, the monoidal construction
of Section~\ref{sec:MGW} still applies. 

Let
$L:\Z^\ell\to\R^n$ be given by $L(e_j)=B_j$, the $j$-th row of a real
$\ell\times n$ matrix $B$, and take $S=\mathbb N_0^\ell$ and
$W_\mu=\C^n$.

Interpreting the quasi-monomials on the
positive orthant $\R_{>0}^n$, the element
\[
(\lambda)_0+\sum_{j=1}^\ell
(A_j)_{\varepsilon_j}
\]
corresponds, after setting $a=\mathbf 1$,
to the quasi-polynomial system
\[
\dot x_i=x_i\Bigl(
\lambda_i+\sum_{j=1}^\ell A_{ij}
x_1^{B_{j1}}\cdots x_n^{B_{jn}}
\Bigr),
\qquad i=1,\ldots,n.
\]
For real coefficients $\lambda$ and $A$,
this defines a real differential systems
on $\R_{>0}^n$
studied by Brenig and Goriely \cite{Brenig1988,BrenigGoriely1989}.
Thus Bruno's form \eqref{sysB} and the quasi-polynomial formalism are
two instances of the same construction: in both, the vector field is
determined by the coefficient vectors and the degree map, and the
bracket \eqref{eq:BL} depends only on these data.

\section{Formal series}\label{sec:completion}

In the preceding section we introduced discrete Witt algebras of
finite sums. To work with formal vector fields, we must extend the
bracket to infinite sums. We first give a condition on the index set
that makes this extension possible, and then consider the classes of
index sets used in the sequel: subsets of $\mathbb N_0^\ell$, the
Bruno set, and finitely generated pointed monoids.

\subsection{Finite decompositions and formal series}

The following property is familiar for Cauchy products of formal
series over monoids; see
\cite[Sec.~4, Eq.~(3)]{PoinsotDuchampTollu2010}. We shall use it also
for index sets that are not monoids.

\begin{definition}\label{def:FDP}
A subset $D\subseteq\Z^\ell$ has the \emph{finite decomposition
property} if, for every $\kappa\in\Z^\ell$, the set
\[
\{(\mu,\nu)\in D\times D:\ \mu+\nu=\kappa\}
\]
is finite.
\end{definition}

The analogy with the Cauchy product concerns the collection of
contributions whose indices sum to a fixed output index. In the
present setting, each contribution is the vector
\[
B^L_{\mu,\nu}(F_\mu,G_\nu)
=\langle L(\nu),F_\mu\rangle G_\nu-\langle L(\mu),G_\nu\rangle F_\mu
\]
rather than a product of scalar coefficients. The finite
decomposition property ensures that only finitely many pairs
$(\mu,\nu)$ contribute to each coefficient of the bracket.

\begin{theorem}\label{thm:product-completion}
Let $S\subseteq\Z^\ell$ contain $0$, and assume that
$\A_{S,L}^{\mathrm{fin}}$ satisfies \textup{(H1)} and \textup{(H2)}.
If $S$ has the finite decomposition property, then the space of
formal series
\[
\widehat\A_{S,L}=\prod_{\mu\in S}\A_\mu
\]
is a Lie algebra under the coefficientwise bracket
\begin{equation}\label{eq:completed-bracket}
[F,G]=\sum_{\kappa\in S}
\Bigl(\sum_{\substack{\mu,\nu\in S\\ \mu+\nu=\kappa}}
B^L_{\mu,\nu}(F_\mu,G_\nu)\Bigr)_\kappa ,
\qquad
F=\sum_{\mu\in S}(F_\mu)_\mu,\quad G=\sum_{\nu\in S}(G_\nu)_\nu .
\end{equation}
\end{theorem}

\begin{proof}
By the finite decomposition property, for every $\kappa\in S$ there
are only finitely many pairs $(\mu,\nu)\in S\times S$ with
$\mu+\nu=\kappa$, so each coefficient in
\eqref{eq:completed-bracket} is a finite sum. By \textup{(H1)}, these
coefficients belong to $W_\kappa$, so the bracket is well defined on
$\widehat\A_{S,L}$. Bilinearity and skew-symmetry follow from the
corresponding properties of the bracket on
$\A_{S,L}^{\mathrm{fin}}$, and for finite sums
\eqref{eq:completed-bracket} coincides with \eqref{eq:bracket}.

To prove the Jacobi identity, let $F,G,H\in\widehat\A_{S,L}$ and fix
$\tau\in S$. Let $D_\tau\subseteq S$ be the set of all indices
occurring as $\mu$, $\nu$ or $\rho$ in a triple
$(\mu,\nu,\rho)\in S^3$ with $\mu+\nu+\rho=\tau$ such that at least
one of $\mu+\nu$, $\nu+\rho$, $\rho+\mu$ lies in $S$. 

By the finite decomposition property,
$D_\tau$ is finite: there are finitely many
decompositions $\tau=\kappa+\rho$ with
$\kappa,\rho\in S$, and for each of them
finitely many decompositions
$\kappa=\mu+\nu$ with $\mu,\nu\in S$.
The same argument applies to the other
two cyclic permutations.
 The $\tau$-components of $[[F,G],H]$, $[[G,H],F]$
and $[[H,F],G]$ depend only on the components of $F$, $G$, $H$ with
indices in $D_\tau$. Let $F',G',H'\in\A_{S,L}^{\mathrm{fin}}$ be the
truncations of $F,G,H$ to these indices. Then the $\tau$-component of
$[[F,G],H]+[[G,H],F]+[[H,F],G]$ equals that of
$[[F',G'],H']+[[G',H'],F']+[[H',F'],G']$, which vanishes by
\textup{(H2)}. Since $\tau$ is arbitrary, the Jacobi identity holds
in $\widehat\A_{S,L}$.
\end{proof}

By Proposition~\ref{pro:embedding}, the hypotheses of
Theorem~\ref{thm:product-completion} are satisfied whenever
\textup{(H1)} and the cancellation condition \textup{(C)} hold.

\subsection{Index sets with finite decompositions}

\paragraph{Subsets of the nonnegative orthant.}
In the parameter setting, indices are exponent vectors of
monomials in the parameters, so $S\subseteq\mathbb N_0^\ell$.
The following statement is obvious. 
\begin{lemma}\label{lem:FDP-orthant}
Every subset $D\subseteq\mathbb N_0^\ell$ has the finite
decomposition property.
\end{lemma}

In particular, the index sets $S_L$ of \eqref{eq:SL-Bruno} have the
finite decomposition property for every integral degree map $L$, and
Theorem~\ref{thm:product-completion} applies to the Bruno--Witt
algebras $\mathcal B_L$ of Definition~\ref{def:BW}. We denote the
resulting Lie algebra of formal series by
\[
\widehat{\mathcal B}_L=\widehat\A_{S_L,L}.
\]

\paragraph{The case of  Bruno set.}
In case \textup{(F)}, $L=\mathrm{id}$ and
the index set is the Bruno set $\mathbf N$
itself. Unlike the index sets $S_L$ of
\eqref{eq:SL-Bruno}, the Bruno set may
contain indices with negative coordinates,
so Lemma~\ref{lem:FDP-orthant} does not
apply in general.

 Recall that $\operatorname{ord}(P)=\|P\|$ for
$P\in\mathbf N$, and that a nonzero vector field $(F\odot x)x^P$ is
homogeneous of ordinary degree $\operatorname{ord}(P)+1$; the
order-zero components represent linear vector fields, and the
components of positive order represent nonlinear terms.

It is  straightforward to verify the following statement. 
\begin{lemma}\label{lem:BWfinite}
For every integer $k\ge0$, the set
$\{P\in\mathbf N:\ \operatorname{ord}(P)\le k\}$ is finite.
Consequently, ordering $\mathbf N$ first by increasing order and then
lexicographically gives a well-ordering of $\mathbf N$.
\end{lemma}

\begin{corollary}\label{cor:BrunoFDP}
The Bruno set $\mathbf N$ has the finite decomposition property.
\end{corollary}
\begin{proof}
Fix $R\in\Z^n$. For $P,Q\in\mathbf N$ we have
$\|P+Q\|=\operatorname{ord}(P)+\operatorname{ord}(Q)\ge0$, so there
are no decompositions if $\|R\|<0$. If $\|R\|\ge0$, every
decomposition $R=P+Q$ satisfies $0\le\operatorname{ord}(P)\le\|R\|$.
By Lemma~\ref{lem:BWfinite}, only finitely many $P$ are possible, and
$Q=R-P$ is then determined.
\end{proof}

\begin{corollary}\label{cor:formalB}
The space $\widehat{\mathcal B}=\prod_{P\in\mathbf N}\A_P$ is a Lie
algebra, and the map
\[
\widehat{\mathfrak T}\Bigl(\sum_{P\in\mathbf N}(F_P)_P\Bigr)
=\sum_{P\in\mathbf N}(F_P\odot x)x^P
\]
is a Lie algebra isomorphism of $\widehat{\mathcal B}$ onto the Lie
algebra of formal power series vector fields vanishing at the origin.
\end{corollary}

\begin{proof}
The first assertion follows from Theorem~\ref{thm:product-completion}
and Corollary~\ref{cor:BrunoFDP}. By Lemma~\ref{lem:BWfinite}, each
homogeneous polynomial degree receives contributions from finitely
many $P$, so $\widehat{\mathfrak T}$ is well defined, and it is
bijective by the argument in the proof of
Proposition~\ref{pro:BW}.
Since the bracket of formal power series
vector fields is computed degree by degree,
and each homogeneous degree receives
contributions from only finitely many
pairs of homogeneous components, bracket
preservation follows from the corresponding
property of $\mathfrak T$ on finite sums.
\end{proof}

\paragraph{Pointed affine monoids.}
Recall that an \emph{affine monoid} is a finitely generated additive
submonoid of $\Z^\ell$. It is called \emph{pointed} (or
\emph{positive}) if $S\cap(-S)=\{0\}$, that is, if $0$ is the only
element of $S$ with an additive inverse in $S$.

\begin{proposition}\label{prop:positive-affine}
Let $S\subseteq\Z^\ell$ be a pointed affine monoid. Then there is an
integral linear form $\eta:\Z^\ell\to\Z$ whose restriction
$\omega=\eta|_S:S\to\mathbb N_0$ satisfies $\omega(\mu)>0$ for every
$\mu\ne0$. Moreover, each set
\[
S_{\le d}=\{\mu\in S:\ \omega(\mu)\le d\},\qquad d\ge0,
\]
is finite. Consequently, $S$ has the finite decomposition property.
\end{proposition}

\begin{proof}
For $S=\{0\}$, take $\eta=0$. Otherwise, write
$S=\mathbb N_0s_1+\cdots+\mathbb N_0s_r$ with nonzero generators
$s_1,\ldots,s_r$. Since $S$ is pointed, it is a positive affine
monoid in the terminology of \cite{BrunsGubeladze2009}, and by
\cite[Proposition~2.17]{BrunsGubeladze2009} it admits a positive
grading, that is, an additive map $\gamma:S\to\mathbb N_0$ with
$\gamma(\mu)>0$ for every nonzero $\mu\in S$.

Let $\operatorname{gp}(S)=\{\mu-\nu:\ \mu,\nu\in S\}$ be the subgroup
of $\Z^\ell$ generated by $S$. The grading extends to a group
homomorphism $\widetilde\gamma:\operatorname{gp}(S)\to\Z$,
$\widetilde\gamma(\mu-\nu)=\gamma(\mu)-\gamma(\nu)$, which is well
defined: if $\mu-\nu=\mu'-\nu'$, then $\mu+\nu'=\mu'+\nu$, and
additivity gives $\gamma(\mu)+\gamma(\nu')=\gamma(\mu')+\gamma(\nu)$.
Extending scalars gives a $\mathbb Q$-linear functional on
$\operatorname{span}_{\mathbb Q}\operatorname{gp}(S)$. Choose a basis
of this subspace, complete it to a basis of $\mathbb Q^\ell$, and
assign the value zero on the additional basis vectors; this extends
the functional to a $\mathbb Q$-linear map
$\eta_{\mathbb Q}:\mathbb Q^\ell\to\mathbb Q$. Choose a positive
integer $N$ clearing the denominators of the coefficients of
$\eta_{\mathbb Q}$ in the standard coordinates. Then
$\eta=N\eta_{\mathbb Q}|_{\Z^\ell}$ is an integral linear form, and
$\omega(\mu)=N\gamma(\mu)>0$ for $\mu\in S\setminus\{0\}$.

Now let $\mu=\sum_{i=1}^rc_is_i$ with $c_i\in\mathbb N_0$ and
$\omega(\mu)\le d$. By additivity,
$\sum_ic_i\omega(s_i)\le d$, and since each $\omega(s_i)$ is
positive, $0\le c_i\le\lfloor d/\omega(s_i)\rfloor$. There are only
finitely many such tuples, so $S_{\le d}$ is finite.

Finally, fix $\kappa\in\Z^\ell$. If $\kappa\notin S$, there is no
decomposition $\kappa=\mu+\nu$ with $\mu,\nu\in S$, since $S$ is
closed under addition. If $\kappa\in S$, every such decomposition
satisfies $\omega(\kappa)=\omega(\mu)+\omega(\nu)$, so
$\mu\in S_{\le\omega(\kappa)}$, and $\nu=\kappa-\mu$ is determined.
\end{proof}

Consequently, Theorem~\ref{thm:product-completion} applies to every
MGW-algebra whose index set is a pointed affine monoid.

\begin{remark}\label{rem:pointed-not-enough}
Finite generation cannot simply be omitted. The monoid
\[
S=\{0\}\cup\{(p,k)\in\Z^2:\ p>0\}
\]
is pointed, but $(2,0)=(1,k)+(1,-k)$ for every $k\in\Z$, so it does
not have the finite decomposition property. Conversely, finite
generation is not necessary: the monoid
\[
\{(0,0)\}\cup\{(p,q)\in\mathbb N_0^2:\ q\ge1,\ p\ge q\}
\]
is not finitely generated, since each $(p,1)$ with $p\ge1$ is not a
sum of two nonzero elements, but it has the finite decomposition
property by Lemma~\ref{lem:FDP-orthant}.
\end{remark}

\subsection{Realization of formal series}

The realization map extends to formal series coefficientwise in the
parameters.

\begin{proposition}\label{pro:formal-realization}
Let $S\subseteq\mathbb N_0^\ell$, and assume \textup{(H1)},
\textup{(C)} and \textup{(N)}. Then
\[
\widehat{\mathfrak T}_L\Bigl(\sum_{\mu\in S}(F_\mu)_\mu\Bigr)
=\sum_{\mu\in S}a^\mu(F_\mu\odot x)x^{L(\mu)}
\]
is an injective Lie algebra homomorphism
of $\widehat\A_{S,L}$ into the Lie algebra
of formal power series in the parameters $a$
whose coefficients are finite linear
combinations of quasi-monomial vector fields,
the bracket being computed coefficientwise
in $a$.
\end{proposition}
\begin{proof}
The coefficient of $a^\kappa$ in the bracket
of two such series involves only finitely
many pairs $(\mu,\nu)\in S\times S$ with
$\mu+\nu=\kappa$.
Hence bracket preservation follows from
Corollary~\ref{pro:realization} applied to
finite truncations, as in the proof of
Theorem~\ref{thm:product-completion}.

Moreover, if
\[
\widehat{\mathfrak T}_L
\Bigl(\sum_{\mu\in S}(F_\mu)_\mu\Bigr)=0,
\]
then the coefficient of every parameter
monomial $a^\mu$ vanishes.
By \textup{(N)}, this implies $F_\mu=0$
for every $\mu\in S$.
Thus $\widehat{\mathfrak T}_L$ is injective.
\end{proof}
If $L$ is not injective, infinitely many indices may share an
exponent, and setting $a=\mathbf 1$ in a formal series may then
produce infinite sums of numbers. The following condition excludes
this.

\begin{proposition}\label{pro:specialization}
Let $S\subseteq\mathbb N_0^\ell$,
let $L:\Z^\ell\to\Z^n$ be an integral
degree map, and assume \textup{(H1)}
and \textup{(C)}.
Suppose that there exists an integral
linear form $\eta:\Z^n\to\Z$ such that
\[
\eta(L(e_j))\ge1,
\qquad j=1,\ldots,\ell.
\]
Then, for every $P\in\Z^n$, the set
$
\{\mu\in\mathbb N_0^\ell:L(\mu)=P\}
$
is finite.
Moreover, the monoid
$
M=L(\mathbb N_0^\ell)
$
is a pointed affine monoid, and the map
\[
\widehat\pi:
\widehat\A_{S,L}\longrightarrow
\widehat\A_M,
\]
where the coefficient spaces of
$\widehat\A_M$ are all equal to $\C^n$,
defined by
\[
\widehat\pi
\Bigl(\sum_{\mu\in S}(F_\mu)_\mu\Bigr)
=
\sum_{P\in M}
\Bigl(
\sum_{\substack{\mu\in S\\L(\mu)=P}}
F_\mu
\Bigr)_P,
\]
is a Lie algebra homomorphism.

If, in addition, \textup{(N)} holds,
the formal Laurent-type representation
of $\widehat\pi(F)$ is obtained by
setting $a=\mathbf 1$ in
$\widehat{\mathfrak T}_L(F)$.
\end{proposition}

\begin{proof}
By additivity,
\[
\eta(L(\mu))
=
\sum_{j=1}^\ell\mu_j\eta(L(e_j))
\ge|\mu|
\]
for every $\mu\in\mathbb N_0^\ell$.
Thus $L(\mu)=P$ implies
$|\mu|\le\eta(P)$, which leaves only
finitely many choices of $\mu$.

The monoid $M$ is finitely generated
by $L(e_1),\ldots,L(e_\ell)$.
Moreover, $\eta(P)>0$ for every
nonzero $P\in M$, so $M$ is pointed.
By Proposition~\ref{prop:positive-affine},
$M$ has the finite decomposition property.
Hence $\widehat\A_M$ is well defined.

To prove bracket preservation, fix $R\in M$.
The coefficient of index $R$ in
$[\widehat\pi(F),\widehat\pi(G)]$ is
\[
\sum_{\substack{P,Q\in M\\P+Q=R}}
\sum_{\substack{\mu,\nu\in S\\
L(\mu)=P,\ L(\nu)=Q}}
B_{P,Q}(F_\mu,G_\nu).
\]
All these sums are finite.
Since
\[
B_{L(\mu),L(\nu)}(F_\mu,G_\nu)
=
B^L_{\mu,\nu}(F_\mu,G_\nu),
\]
and, by \textup{(C)}, the terms with
$\mu+\nu\notin S$ vanish, the above
expression equals the coefficient of
index $R$ in $\widehat\pi([F,G])$.
Thus $\widehat\pi$ preserves brackets.

Finally, grouping the terms of
$\widehat{\mathfrak T}_L(F)$ according
to their exponents and setting
$a=\mathbf 1$ gives
\[
\sum_{P\in M}
\left(
\left(
\sum_{\substack{\mu\in S\\L(\mu)=P}}
F_\mu
\right)\odot x
\right)x^P,
\]
which is precisely the formal Laurent-type
representation of $\widehat\pi(F)$.
\end{proof}

\begin{remark}
For an integral degree map
$L:\Z^\ell\to\Z^n$, the following
conditions are equivalent:
\begin{enumerate}
\item Every fiber of the restriction of
$L$ to $\mathbb N_0^\ell$ is finite.
\item $\ker L\cap\mathbb N_0^\ell=\{0\}$.
\item There exists an integral linear
form $\eta:\Z^n\to\Z$ such that
$\eta(L(e_j))\ge1$ for every
$j=1,\ldots,\ell$.
\end{enumerate}
The implication \textup{(3)}$\Rightarrow$
\textup{(1)} follows from
Proposition~\ref{pro:specialization}.
If \textup{(2)} fails, then the fiber
of zero is infinite, which proves
\textup{(1)}$\Rightarrow$\textup{(2)}.

Finally, under \textup{(2)}, the monoid
$M=L(\mathbb N_0^\ell)$ is pointed and
all its generators $L(e_j)$ are nonzero.
Hence \textup{(2)}$\Rightarrow$\textup{(3)}
follows from
Proposition~\ref{prop:positive-affine}.
\end{remark}


\subsection{The formal Bruno--Witt algebra}\label{sec:formalBW}

For the Bruno set and the coefficient spaces \eqref{WP}, the finite
decomposition property holds by Corollary~\ref{cor:BrunoFDP}, and
Theorem~\ref{thm:product-completion} gives the Lie algebra
\[
\widehat{\mathcal B}=\prod_{P\in\mathbf N}\A_P ,
\]
which we call the \emph{formal Bruno--Witt algebra}. By
Proposition~\ref{pro:BW} and Corollary~\ref{cor:formalB}, the
realization map identifies $\mathcal B$ with the Lie algebra of
polynomial vector fields on $\C^n$ vanishing at the origin, and
$\widehat{\mathcal B}$ with the Lie algebra of formal power series
vector fields vanishing at the origin
(more generally, for an integral degree map
$L$ satisfying \textup{(N)}, the formal
Bruno--Witt algebra
$\widehat{\mathcal B}_L=\widehat\A_{S_L,L}$
is realized, by
Proposition~\ref{pro:formal-realization},
as a Lie algebra of formal power series
vector fields whose coefficients are
formal series in the parameters).

\paragraph{Lie transformations as changes of variables.}
We write formal power series as $f=\sum_{Q\in\N_0^n}f_Qx^Q$, and for
$Q\in\Z^n$ we put $\|Q\|=Q_1+\cdots+Q_n$. For a formal vector field
$X=(X_1,\ldots,X_n)$ with components in $\C[[x]]$, let $D_X$ be the
derivation of $\C[[x]]$ given by $D_Xf=(Df)\,X$, where $Df$ is the row of
first derivatives of $f$. Thus $D_Xx_i=X_i$, and with the convention
$[X,Y]=(DY)X-(DX)Y$ we have
\begin{equation}\label{eq:der-bracket}
[D_X,D_Y]=D_XD_Y-D_YD_X=D_{[X,Y]} ,
\end{equation}
since the second derivatives of $f$ cancel in the commutator. For a
component $(G\odot x)x^P$ with $P$ in the Bruno set and $G\in W_P$, a
direct computation gives
\begin{equation}\label{eq:der-monomial}
D_{(G\odot x)x^P}\,x^Q=\langle Q,G\rangle\,x^{Q+P},
\qquad Q\in\N_0^n .
\end{equation}
Here $Q+P\in\N_0^n$ whenever $\langle Q,G\rangle\neq0$: if $P_j=-1$, then
$G=G_je_j$ by \eqref{WP}, and $\langle Q,G\rangle=Q_jG_j$ vanishes unless
$Q_j\ge1$.

\begin{proposition}\label{prop:formal-coordinate-change}
Let $m\ge1$ and let
\[
H=\sum_{\|P\|\ge m}(H_P)_P\in\widehat{\mathcal B},
\qquad
h=\widehat{\mathfrak T}(H)=\sum_{\|P\|\ge m}(H_P\odot x)x^P .
\]
Then:
\begin{enumerate}
\item[(i)] the series
\[
T_Hf=\exp(D_h)f=\sum_{k\ge0}\frac1{k!}D_h^kf
\]
define an automorphism $T_H$ of the algebra $\C[[x]]$, with inverse
$T_{-H}=\exp(-D_h)$;
\item[(ii)] the formal map $\psi_H=(\psi_1,\ldots,\psi_n)$,
$\psi_i=T_Hx_i$, has the form
\[
\psi_i=x_i\Bigl(
1+\sum_{\substack{P\in\mathbf N_i\\
\|P\|\ge m}}d_{iP}x^P
\Bigr),
\qquad i=1,\ldots,n.
\]
It is invertible with inverse $\psi_{-H}$, and $T_Hf=f\circ\psi_H$ for
every $f\in\C[[x]]$;
\item[(iii)] for every $F\in\widehat{\mathcal B}$, the change of variables
$x=\psi_H(y)$ transforms the system $\dot x=X(x)$,
$X=\widehat{\mathfrak T}(F)$, into the system $\dot y=Y(y)$ with
\[
Y=\widehat{\mathfrak T}\bigl(\exp(\operatorname{ad}H)F\bigr).
\]
\end{enumerate}
\end{proposition}

\begin{proof}
(i) By \eqref{eq:der-monomial},
\[
D_h^k\,x^Q=\sum_{P_1,\ldots,P_k}c_{P_1\cdots P_k}\,x^{Q+P_1+\cdots+P_k},
\qquad \|P_j\|\ge m ,
\]
with numerical coefficients $c_{P_1\cdots P_k}$. A monomial $x^R$ occurs
here only if $\|R\|=\|Q\|+\sum_j\|P_j\|\ge\|Q\|+km$. Thus
$k\le(\|R\|-\|Q\|)/m$, and $\|P_j\|\le\|R\|$ for every $j$. The Bruno set
contains only finitely many exponents of a given order, and only finitely
many $Q\in\N_0^n$ satisfy $\|Q\|\le\|R\|$. Hence the coefficient of $x^R$
in $T_Hf$ is a finite sum for every $f$ and every $R$, and $T_H$ is well
defined. By the Leibniz rule,
\[
\frac{D_h^k(fg)}{k!}=\sum_{i+j=k}\frac{D_h^if}{i!}\,\frac{D_h^jg}{j!},
\]
so $T_H(fg)=T_H(f)\,T_H(g)$. Since $D_h$ commutes with itself,
$\exp(D_h)\exp(-D_h)=\exp(-D_h)\exp(D_h)=\mathrm{id}$; for each
coefficient this is an identity between finite sums. Hence $T_H$ is an
automorphism with inverse $T_{-H}$.

(ii) By \eqref{eq:der-monomial} with
$Q=e_i$, every nonzero term of
$D_h^kx_i$, $k\ge1$, has the form
$x^{e_i+P}=x_ix^P$, where
$P\in\mathbf N_i$ and
$\|P\|\ge km\ge m$.
This gives the stated form of $\psi_i$.
 Since $T_H$ is multiplicative,
$T_Hx^Q=\psi_H^Q$ for $Q\in\N_0^n$, where $\psi_H^Q=\psi_1^{Q_1}\cdots\psi_n^{Q_n}$.
By the form of $\psi_i$, the series $\psi_H^Q$ contains only monomials
$x^R$ with $\|R\|\ge\|Q\|$. Hence for $f=\sum f_Qx^Q$ the coefficient of
$x^R$ in $\sum_Qf_Q\psi_H^Q=f\circ\psi_H$ is a finite sum, and it agrees
with the coefficient of $x^R$ in $T_Hf$. Applying this to $T_{-H}$ and
using $T_HT_{-H}=T_{-H}T_H=\mathrm{id}$, we get
$\psi_H\circ\psi_{-H}=\psi_{-H}\circ\psi_H=\mathrm{id}$.

(iii)
Since the bracket of homogeneous components adds their orders,
$(\operatorname{ad}H)^kF$ has order at least $km$.
Hence $\exp(\operatorname{ad}H)F$ is well defined
coefficientwise in $\widehat{\mathcal B}$.

By the chain rule, $x=\psi_H(y)$ transforms $\dot x=X(x)$ into
$\dot y=Y(y)$ if and only if
\[
(D\psi_H)\,Y=X\circ\psi_H .
\]
The $i$-th row of this identity reads
$D_Y(T_Hx_i)=T_H(D_Xx_i)$, by (ii).
Thus it is enough to show that
\[
D_Y=T_H\,D_X\,T_H^{-1}
\qquad\text{for }
Y=\widehat{\mathfrak T}
\bigl(\exp(\operatorname{ad}H)F\bigr).
\]

The identity
\[
e^{A}Be^{-A}
=\sum_{k\ge0}\frac1{k!}(\operatorname{ad}A)^kB
\]
holds for $A=D_h$ and $B=D_X$.
Indeed, $D_X$ does not decrease the degree, whereas
$D_h$ increases it by at least $m$. Hence, as in (i),
each coefficient receives contributions from only
finitely many terms on both sides, and all
rearrangements of the sums are legitimate.
Using \eqref{eq:der-bracket}, we obtain
\[
T_HD_XT_H^{-1}
=\sum_{k\ge0}\frac1{k!}(\operatorname{ad}D_h)^kD_X
=\sum_{k\ge0}\frac1{k!}\,D_{(\operatorname{ad}h)^kX}.
\]
Since $\widehat{\mathfrak T}$ is a Lie algebra homomorphism
by Corollary~\ref{cor:formalB},
\[
(\operatorname{ad}h)^kX
=\widehat{\mathfrak T}
\bigl((\operatorname{ad}H)^kF\bigr),
\]
and the last sum equals $D_Y$.
\end{proof}

\begin{remark}\label{rem:Murdock-Lie-series}
Proposition~\ref{prop:formal-coordinate-change}\textup{(iii)} is a formal
version, at $s=1$, of the theorem on Lie series for vector fields
\cite[Theorem~4.4.8]{Murdock}. 
Our version requires neither the existence
of an analytic flow nor convergence.
In addition, it shows that the Lie series can be computed
in $\widehat{\mathcal B}$ before realization.
\end{remark}

\subsection{Orders and formal Lie transformations}
\label{sec:filtrations}

Let $S\subseteq\Z^\ell$ contain $0$,  $L$ be a degree map, and let
$(W_\mu)_{\mu\in S}$ satisfy \textup{(H1)} and \textup{(H2)} of
Section~\ref{sec:LB}. We impose the following additional assumptions:
\begin{itemize}
\item[(O1)] \emph{Compatible order.} There is a map
$\omega:S\to\mathbb N_0$ such that, whenever $\mu,\nu,\mu+\nu\in S $
\[
\omega(\mu+\nu)=\omega(\mu)+\omega(\nu)
\qquad\text{whenever }\mu,\nu,\mu+\nu\in S.
\]
\item[(O2)] \emph{Finite sublevel sets.} For every $d\ge0$, the set
$\{\mu\in S:\ \omega(\mu)\le d\}$ is finite.
\end{itemize}

For $F=\sum_{\mu\in S}(F_\mu)_\mu\in\widehat\A_{S,L}$ we call
$(F_\mu)_\mu$ its component of index $\mu$, and $\omega(\mu)$ the
\emph{order} of that component. We say that $F$ \emph{has order at
least $d$} if $F_\mu=0$ whenever $\omega(\mu)<d$, and that $F$ has
\emph{positive order} if it has order at least $1$. The
\emph{truncation} of $F$ at order $d$ is the finite sum
\[
[F]_{<d}=\sum_{\omega(\mu)<d}(F_\mu)_\mu ,
\]
which is finite by \textup{(O2)}.

\begin{example}\label{ex:orders}
\textup{(a)} For the Bruno set and $L=\mathrm{id}$, the order
$\omega(P)=\operatorname{ord}(P)=\|P\|$ satisfies \textup{(O1)}, and
\textup{(O2)} holds by Lemma~\ref{lem:BWfinite}. The components of
order zero are the linear vector fields, and the components of order
$d$ are vector fields whose entries are homogeneous polynomials of
total  degree $d+1$.

\textup{(b)} For every subset $S\subseteq\mathbb N_0^\ell$, the total
degree $\omega(\mu)=|\mu|=\mu_1+\cdots+\mu_\ell$ in the parameters
satisfies \textup{(O1)} and \textup{(O2)}. If, in addition, a linear
form $\eta$ as in Proposition~\ref{pro:specialization} exists, then
$\omega=\eta\circ L$ is another admissible choice.

\textup{(c)} For a pointed affine monoid, the map $\omega$ of
Proposition~\ref{prop:positive-affine} satisfies \textup{(O1)} and
\textup{(O2)}.
\end{example}

The choice of $\omega$ matters for normalization, since it
decides which components count as higher order. In the
parameter setting, if every parameter multiplies a nonlinear
monomial in the original system, then
$d_j:=\|L(\varepsilon_j)\|\ge1$ for every $j$. Putting
\[
d_{\min}=\min_{1\le j\le\ell}d_j,
\qquad
d_{\max}=\max_{1\le j\le\ell}d_j,
\]
we obtain
\[
d_{\min}|\mu|
\le \|L(\mu)\|
\le d_{\max}|\mu|,
\qquad \mu\in\N_0^\ell.
\]
Thus the parameter order $|\mu|$ and the exponent order
$\|L(\mu)\|$ are equivalent, and both satisfy
\textup{(O1)} and \textup{(O2)}.

\begin{proposition}\label{pro:formal}
Under \textup{(H1)}, \textup{(H2)}, \textup{(O1)} and \textup{(O2)},
the following hold.
\begin{enumerate}
\item[(i)] The bracket \eqref{eq:bracket} extends coefficientwise to a
Lie bracket on $\widehat\A_{S,L}$, given by
\eqref{eq:completed-bracket}.
\item[(ii)] If $U$ has order at least $p$ and $V$ has order at least
$q$, then $[U,V]$ has order at least $p+q$. Moreover, the truncation
$\bigl[[U,V]\bigr]_{<d}$ depends only on $[U]_{<d}$ and $[V]_{<d}$.
\item[(iii)] For every $H$ of positive order, the formal exponential
\begin{equation} \label{eq:expad}
\exp(\operatorname{ad}H)=\sum_{j\ge0}\frac{(\operatorname{ad}H)^j}{j!}
\end{equation}
is a Lie algebra automorphism of $\widehat\A_{S,L}$ with inverse
$\exp(-\operatorname{ad}H)$. If $H$ has order at least $m$, then
$\exp(\operatorname{ad}H)F-F$ has order at least $m$ for every $F$;
that is, $\exp(\operatorname{ad}H)$ does not change the components of
order less than $m$.
\end{enumerate}
\end{proposition}

\begin{proof}
(i) By \textup{(O1)} and \textup{(O2)}, every $\kappa\in S$ has only
finitely many decompositions $\kappa=\mu+\nu$ with $\mu,\nu\in S$, since
both summands have order at most $\omega(\kappa)$. 
This is all that is used in the proof of
Theorem~\ref{thm:product-completion}, so its proof applies
without modification.

(ii) Write
\[
U=\sum_{\mu\in S}(U_\mu)_\mu,
\qquad
V=\sum_{\nu\in S}(V_\nu)_\nu.
\]
The component of $[U,V]$ of index $\kappa$ is a sum of brackets
of homogeneous components $(U_\mu)_\mu$ and $(V_\nu)_\nu$
with $\mu+\nu=\kappa$.
By \textup{(O1)}, $\omega(\kappa)=\omega(\mu)+\omega(\nu)$.
If $\omega(\kappa)<p+q$, then $\omega(\mu)<p$ or
$\omega(\nu)<q$, so every such bracket vanishes.
If $\omega(\kappa)<d$, then $\omega(\mu),\omega(\nu)<d$,
so only components of $U$ and $V$ of order less than $d$
contribute.

(iii) Let $H\in\widehat\A_{S,L}$ have positive order and
let $F\in\widehat\A_{S,L}$ be arbitrary.
By (ii), $(\operatorname{ad}H)^jF$ has order at least $j$.
Let $H$ have positive order. By (ii), $(\operatorname{ad}H)^jF$
has order at least $j$. Consequently, for each fixed index $\kappa$,
the $\kappa$-component of $(\operatorname{ad}H)^jF$ vanishes whenever
$j>\omega(\kappa)$, and \eqref{eq:expad} is well defined
coefficientwise.

By the Jacobi identity,
$[H,[U,V]]=[[H,U],V]+[U,[H,V]]$, and induction on $j$ gives
\[
(\operatorname{ad}H)^j[U,V]
=\sum_{i=0}^{j}\binom ji
\bigl[(\operatorname{ad}H)^iU,(\operatorname{ad}H)^{j-i}V\bigr].
\]
Multiplying by $1/j!$ and summing yields
$\exp(\operatorname{ad}H)[U,V]
=[\exp(\operatorname{ad}H)U,\exp(\operatorname{ad}H)V]$; all
rearrangements are legitimate because only finitely many terms
contribute to each fixed output index. Similarly,
\[
\exp(\operatorname{ad}H)\exp(-\operatorname{ad}H)F
=\sum_{k\ge0}\Bigl(\sum_{j=0}^{k}\frac{(-1)^j}{(k-j)!\,j!}\Bigr)
(\operatorname{ad}H)^kF=F,
\]
since the inner sum equals $1$ for $k=0$ and $0$ for $k\ge1$;
reversing the two exponentials gives the same result. Finally, if $H$
has order at least $m$, then by (ii) every term
$(\operatorname{ad}H)^jF$ with $j\ge1$ has order at least $m$.
\end{proof}
\begin{remark}\label{rem:filtration-language}
The above construction can also be formulated
in the language of complete filtered Lie
algebras. Indeed, the elements of order at
least $d$ form a decreasing filtration by
ideals, and the space $\widehat\A_{S,L}$ is
complete with respect to this filtration.
However, since $\widehat\A_{S,L}$ is defined
directly as the product of its homogeneous
spaces, there is no need to introduce
a filtration topology explicitly.
All formal operations are justified
componentwise by the finiteness of the
contributions to each component.
In particular, infinite sequences of
successive Lie transformations can be
handled by stabilization of components
rather than by invoking convergence in
a complete filtered Lie algebra.
\end{remark}

\section{Poincar\'e-Dulac normal forms}\label{sec:normalization} 

\subsection{One-step normalization}\label{subsec:onestep}

\paragraph{The ordering.}  Let $\omega$ satisfies \textup{(O1)} and \textup{(O2)}.
We order $S$ first by increasing order and then lexicographically:
for distinct $\mu,\nu\in S$ we write $\mu\prec\nu$ if the first
nonzero entry of
\[
\bigl(\omega(\nu)-\omega(\mu),\ \nu_1-\mu_1,\ldots,\nu_\ell-\mu_\ell\bigr)
\]
is positive. This is a well-ordering of $S$. Indeed, every nonempty
subset $T\subseteq S$ has a least value of $\omega$; the elements of
$T$ with that value form a finite set by \textup{(O2)}, and its
lexicographically least element is the least element of $T$.
Moreover, every element of $S$ has only finitely many predecessors.
Hence, if $S$ is infinite, it can be enumerated as
\[
S=\{\mu_0,\mu_1,\mu_2,\ldots\},\qquad \mu_0\prec\mu_1\prec\mu_2\prec\cdots ;
\]
if $S$ is finite, we use its finite ordered list instead, and all
constructions below terminate.

By \textup{(O1)}, the ordering is compatible with admissible
translations: if $\mu,\nu,\rho,\mu+\rho,\nu+\rho\in S$, then
\[
\mu\prec\nu\quad\Longrightarrow\quad\mu+\rho\prec\nu+\rho .
\]
In particular, $0\prec\rho$ implies $\mu\prec\mu+\rho$ whenever
$\mu,\rho,\mu+\rho\in S$.

For the Bruno set in case (F) we take
$\omega=\operatorname{ord}$; for a pointed affine monoid, the order
of Proposition~\ref{prop:positive-affine}; and for an index set
$S\subseteq\mathbb N_0^\ell$, for instance the total degree
$\omega(\mu)=|\mu|$.

\paragraph{Admissible linear parts.}
The components of order zero play the role of the linear part.

\begin{definition}\label{def:admissible}
An element $A\in\A_{S,L}^{\mathrm{fin}}$ is called an
\emph{admissible linear part} if it has the form
\begin{equation}\label{eq:admissible-linear}
A=(\lambda)_0+N,
\qquad
N=\sum_{\rho\in T}(N_\rho)_\rho ,
\end{equation}
where $\lambda\in W_0$, $T$ is a finite subset of $S$, and for every
$\rho\in T$
\[
\omega(\rho)=0,\qquad 0\prec\rho,\qquad
\langle L(\rho),\lambda\rangle=0 .
\]
\end{definition}

Since
\[
[(\lambda)_0,(G)_\mu]
=
\bigl(B^L_{0,\mu}(\lambda,G)\bigr)_\mu
=
\langle L(\mu),\lambda\rangle(G)_\mu,
\]
the last condition implies $[(\lambda)_0,N]=0$:
the diagonal part $(\lambda)_0$ commutes with $N$.

For the formal  Bruno--Witt algebra, the nonzero indices  of order
zero are $e_j-e_i$ with $i\ne j$, and $0\prec e_j-e_i$ holds exactly
when $j<i$. The realization of the term $(N_{e_j-e_i})_{e_j-e_i}$ under $\widehat {\mathfrak{T}}$ represents the linear
field $x_je_i$, so $N$ is a strictly lower-triangular linear vector
field, and the condition $\langle e_j-e_i,\lambda\rangle=\lambda_j-
\lambda_i=0$ means that $N$ only connects equal eigenvalues. Since
$[(\lambda)_0,N]=0$, the decomposition $A=(\lambda)_0+N$ is the
Jordan--Chevalley decomposition of the linear part. In particular,
this class includes linear parts in lower triangular Jordan normal
form.

Since every $\rho\in T$ has order zero and satisfies
$0\prec\rho$, every nonzero bracket
\[
[(N_\rho)_\rho,(G)_\mu]
\]
has the same order as $(G)_\mu$ and an index strictly
greater than $\mu$. Thus $\operatorname{ad}N$ preserves
each order level and is strictly triangular with respect
to the ordering $\prec$. Since each order level is finite
by \textup{(O2)}, $\operatorname{ad}N$ is nilpotent on
every order level.

We consider elements of the Lie algebra $\widehat\A_{S,L}$ of formal
series constructed in Section~\ref{sec:completion}
(Theorem~\ref{thm:product-completion} and
Proposition~\ref{pro:formal}) of the form
\begin{equation}\label{eq:formalVF}
F=A+\sum_{\substack{\mu\in S\\ \omega(\mu)>0}}(F_\mu)_\mu ,
\qquad F_\mu\in W_\mu ,
\end{equation}
where $A\in\A_{S,L}^{\mathrm{fin}}\subseteq\widehat\A_{S,L}$ is an
admissible linear part, and the sum may be infinite. Equivalently,
$F\in\widehat\A_{S,L}$, its component of order zero is $A$, and $F-A$
has a positive order. The word ``linear'' refers here
to order zero.

Under the realizations of Section~\ref{sec:completion}, such an $F$ is mapped to 
 a formal vector field. For the formal  Bruno--Witt algebra,
$\widehat{\mathfrak T}(F)$ is a formal power series vector field
vanishing at the origin, with linear part $\widehat{\mathfrak T}(A)$
and nonlinear part $\widehat{\mathfrak T}(F-A)$
(Corollary~\ref{cor:formalB}); this is the classical setting of
system~\eqref{sys}. In case (P),
$\widehat{\mathfrak T}_L(F)$ is a family of such vector fields whose
coefficients are formal power series in the parameters
(Proposition~\ref{pro:formal-realization}). For a general discrete
Witt algebra, however, the components of order zero need not be
linear vector fields.

\paragraph{Resonance and normal forms.} For an element  $F$ of the form \eqref{eq:formalVF}
an index $\mu\in S$ is called \emph{resonant} if
\be \label{LmuR}
\langle L(\mu),\lambda\rangle=0,
\ee
and a term $(F)_\mu$ is called
resonant if its index is resonant. 

In case \textup{(F)}
 $\ell=n$ and $L=\mathrm{id}$,
so \eqref{LmuR} becomes $\la P,\lambda\ra=0$, which is usual resonant relation used in \cite{BruB,Bru,Martinet,PetekRomanovski2026,RW}. 

\begin{definition}\label{def:NF}
An element  $F$ of the form \eqref{eq:formalVF} is in
\emph{normal form up to the index $\mu_k$}, where
$\omega(\mu_k)>0$, if every nonzero term $(F_\mu)_\mu$ with
$\omega(\mu)>0$ and $\mu\preceq\mu_k$ is resonant. It is in
\emph{Poincar\'e--Dulac normal form} if all its nonzero terms of
positive order are resonant.
\end{definition}

The order-zero part $A$ is not among the terms to be normalized.
For $H\in\widehat\A_{S,L}$ of positive order, we call
$G=\exp(\operatorname{ad}H)F$ the \emph{transform} of $F$ generated
by $H$; it is well defined by Proposition~\ref{pro:formal}.

\begin{theorem}[One step normalization]\label{thm:onestep}
Let $F$ be of the form \eqref{eq:formalVF}, with admissible linear
part \eqref{eq:admissible-linear}. Let $\mu_k\in S$ with
$\omega(\mu_k)>0$, and suppose that every nonzero term of $F$ of
positive order preceding $\mu_k$ is resonant.
\begin{enumerate}
\item[(i)] If $\langle L(\mu_k),\lambda\rangle=0$, then $F$ is in
normal form up to $\mu_k$.
\item[(ii)] If $\langle L(\mu_k),\lambda\rangle\ne0$, put
\[
H_k=\Bigl(\frac{F_{\mu_k}}{\langle L(\mu_k),\lambda\rangle}\Bigr)_{\mu_k}.
\]
Then the transform $G=\exp(\operatorname{ad}H_k)F$ is in normal form
up to $\mu_k$. Moreover, all terms of $F$ with indices preceding
$\mu_k$ are unchanged, and the order-zero part $A$ is preserved.
\end{enumerate}
\end{theorem}

\begin{proof}  
(i) The term of index $\mu_k$ is resonant, and every preceding
term of positive order is resonant by assumption.

(ii) Put $d=\omega(\mu_k)>0$. By
Proposition~\ref{pro:formal}, the transform
\[
G=\exp(\operatorname{ad}H_k)F
\]
is well defined and its order-zero part is $A$.
Moreover,
\[
G=F+[H_k,F]+R,
\]
where $R$ has order at least $2d$.
Using \eqref{eq:admissible-linear}, we obtain
\[
G=F+[H_k,(\lambda)_0]+[H_k,N]+[H_k,F-A]+R.
\]

Since $F-A$ has positive order,
$[H_k,F-A]$ has order at least $d+1$.
Hence all nonzero components of $[H_k,F-A]$ and $R$
have indices strictly greater than $\mu_k$.

Furthermore,
\[
[H_k,N]=\sum_{\rho\in T}[H_k,(N_\rho)_\rho],
\]
and each nonzero summand has index $\mu_k+\rho\in S$.
Since $0\prec\rho$, compatibility of the ordering
with admissible translations gives
\[
\mu_k\prec\mu_k+\rho.
\]
Finally, by \eqref{eq:bracket},
\be \label{Heq}
[H_k,(\lambda)_0]
=-\langle L(\mu_k),\lambda\rangle H_k
=-(F_{\mu_k})_{\mu_k}.
\ee
Consequently, the component of $G$ of index $\mu_k$
vanishes, and all components with indices preceding
$\mu_k$ remain unchanged.
Hence $G$ is in normal form up to $\mu_k$, with the
same order-zero part $A$.
\end{proof}

\begin{remark}\label{rem:onestep-literature}
For the vector field realizations of  formal  Bruno--Witt algebra, the normalization mechanism
is already present in
\cite[Theorem~2]{PetekRomanovski2026} and
\cite[Theorem~18]{RW}, following Bruno \cite{BruB,Bru}. 
Theorem~\ref{thm:onestep} states the step
under the abstract compatibility and ordering hypotheses used here.
\end{remark}

\paragraph{Compatibility with the realization.}
We now show that normalization in $\widehat\A_{S,L}$ and
normalization of the realized vector fields agree. We first add the
realization needed for monoids.

\begin{proposition}\label{pro:monoid-realization}
Let $\ell=n$, $L=\mathrm{id}$, and let $S\subseteq\Z^n$ be a pointed
affine monoid with compatible coefficient spaces $(W_P)_{P\in S}$.
Let $\mathcal X_S$ be the space of formal vector fields
\[
X=\sum_{P\in S}(F_P\odot x)x^P,\qquad F_P\in W_P ,
\]
with the bracket defined term by term by means of \eqref{eq:BPQ}:
\[
\Bigl[\sum_P(F_P\odot x)x^P,\ \sum_Q(G_Q\odot x)x^Q\Bigr]
=\sum_{R\in S}\Bigl(\sum_{P+Q=R}B_{P,Q}(F_P,G_Q)\odot x\Bigr)x^R .
\]
Then this bracket is well defined, $\mathcal X_S$ is a Lie algebra,
and
\[
\widehat{\mathfrak T}\Bigl(\sum_{P\in S}(F_P)_P\Bigr)
=\sum_{P\in S}(F_P\odot x)x^P
\]
is a Lie algebra isomorphism of $\widehat\A_{S,\mathrm{id}}$ onto
$\mathcal X_S$. For finite sums, the bracket of $\mathcal X_S$ is the
bracket of Laurent vector fields.
\end{proposition}

\begin{proof}
By Proposition~\ref{prop:positive-affine}, $S$ has the finite
decomposition property, so each coefficient of the bracket is a
finite sum. Since $L=\mathrm{id}$ is injective, distinct indices  give
distinct monomials, so $\widehat{\mathfrak T}$ is bijective, and by
construction it maps the bracket \eqref{eq:completed-bracket} onto
the bracket of $\mathcal X_S$. Hence $\mathcal X_S$ is a Lie algebra
and $\widehat{\mathfrak T}$ is an isomorphism, by
Theorem~\ref{thm:product-completion}.  Corollary~\ref{pro:realization} shows that on finite
sums the bracket of $\mathcal X_S$ is the bracket of Laurent vector
fields.
\end{proof}

In the rest of this section, $\widehat{\mathfrak T}$ denotes one of
the following formal realizations:
\begin{itemize}
\item[(a)] \emph{Formal power series vector fields.} $\ell=n$,
$L=\mathrm{id}$, $S=\mathbf N$ with the coefficient spaces
\eqref{WP}, $\omega=\operatorname{ord}$, and $\widehat{\mathfrak T}$
the isomorphism of Corollary~\ref{cor:formalB} onto the formal power
series vector fields vanishing at the origin;

\item[(b)] \emph{Families with parameters.}
$S\subseteq\mathbb N_0^\ell$ satisfying
\textup{(H1)}, \textup{(C)} and \textup{(N)},
with an order $\omega$ satisfying
\textup{(O1)} and \textup{(O2)}, and
$\widehat{\mathfrak T}=\widehat{\mathfrak T}_L$
the injective homomorphism of
Proposition~\ref{pro:formal-realization}
into formal power series in the parameters
with quasi-monomial vector field coefficients.
\item[(c)] \emph{Formal vector fields over a monoid.} $\ell=n$,
$L=\mathrm{id}$, $S\subseteq\Z^n$ a pointed affine monoid with
compatible coefficient spaces, $\omega$ as in
Proposition~\ref{prop:positive-affine}, and $\widehat{\mathfrak T}$
the isomorphism of Proposition~\ref{pro:monoid-realization} onto
$\mathcal X_S$.
\end{itemize}
In all three cases, $\widehat{\mathfrak T}$ is linear and injective,
preserves brackets, and acts componentwise: it maps a homogeneous
element $(G)_\mu$ to the single term
\[
\widehat{\mathfrak T}\bigl((G)_\mu\bigr)=a^\mu(G\odot x)x^{L(\mu)},
\]
where $a^\mu=1$ in cases (a) and (c), and it maps
$\sum_\mu(F_\mu)_\mu$ to the formal sum of the images of its
components; distinct indices give distinct terms. Accordingly, Lie
series of realized vector fields are computed term by term.

\begin{lemma}\label{lem:realization-Lie-transform}
In each of the cases \textup{(a)}, \textup{(b)} and \textup{(c)}, let
$H\in\widehat\A_{S,L}$ of positive order  and $F\in\widehat\A_{S,L}$. Then
\[
\widehat{\mathfrak T}\bigl(\exp(\operatorname{ad}H)F\bigr)
=\exp\bigl(\operatorname{ad}\widehat{\mathfrak T}(H)\bigr)
\widehat{\mathfrak T}(F).
\]
\end{lemma}

\begin{proof}
By induction on $j$, bracket preservation gives
$\widehat{\mathfrak T}\bigl((\operatorname{ad}H)^jF\bigr)
=\bigl(\operatorname{ad}\widehat{\mathfrak T}(H)\bigr)^j
\widehat{\mathfrak T}(F)$ for all $j\ge0$. Every nonzero component of
$(\operatorname{ad}H)^jF$ has order at least $j$ by  Proposition \ref{pro:formal}(ii) , so
at a fixed index $\kappa$ only the terms with $j\le\omega(\kappa)$
contribute. Since $\widehat{\mathfrak T}$ is linear and acts
componentwise, it may be applied term by term to the Lie series.
\end{proof}

Let $F$ be of the form \eqref{eq:formalVF} and
$X=\widehat{\mathfrak T}(F)$.
The order-zero part of $X$ is
\[
\widehat{\mathfrak T}(A)
=(\lambda\odot x)+\widehat{\mathfrak T}(N).
\]
For $\mu\in S$ we call
$X_\mu=\widehat{\mathfrak T}\bigl((F_\mu)_\mu\bigr)
=a^\mu(F_\mu\odot x)x^{L(\mu)}$ the \emph{term of $X$ of index $\mu$}.
For an index $\mu$ with $\omega(\mu)>0$ and
$\langle L(\mu),\lambda\rangle\ne0$, we define the
\emph{realized normalization step}
\[
\widetilde{NF}_\mu(X)=\exp(\operatorname{ad}Y_\mu)X,
\qquad
Y_\mu=\frac{X_\mu}{\langle L(\mu),\lambda\rangle}.
\]
Since $[Y_\mu,(\lambda\odot x)]=-X_\mu$ by
Lemma~\ref{lem:quasi-bracket}, $Y_\mu$ solves
the scalar homological equation associated with
the index $\mu$. The contribution of the
nilpotent part $\widehat{\mathfrak T}(N)$ affects
only terms with greater indices.
\begin{theorem}\label{thm:normalization_commutes}
In each of the cases \textup{(a)}, \textup{(b)} and \textup{(c)}, let
\[
F_1=\sum_{\nu\in S}(F_{1,\nu})_\nu
\in\widehat\A_{S,L}
\]
satisfy the hypotheses of Theorem~\ref{thm:onestep}\textup{(ii)}
for an index $\mu$, and put
\[
H_\mu=
\Bigl(\frac{F_{1,\mu}}
{\langle L(\mu),\lambda\rangle}\Bigr)_\mu,
\qquad
F_2=NF_\mu(F_1)=\exp(\operatorname{ad}H_\mu)F_1.
\]
Then $\widehat{\mathfrak T}(H_\mu)=Y_\mu$ for
$X=\widehat{\mathfrak T}(F_1)$, and the diagram
\[
\begin{tikzcd}
F_1 \arrow[r, "{NF_\mu}"] \arrow[d, "\widehat{\mathfrak T}"']
& F_2 \arrow[d, "\widehat{\mathfrak T}"]\\
\widehat{\mathfrak T}(F_1) \arrow[r, "{\widetilde{NF}_\mu}"']
& \widehat{\mathfrak T}(F_2)
\end{tikzcd}
\]
is commutative.
\end{theorem}

\begin{proof}
Since $\widehat{\mathfrak T}$ is linear and maps
$(F_{1,\mu})_\mu$ to the term $X_\mu$, we have
\[
\widehat{\mathfrak T}(H_\mu)
=\frac{X_\mu}{\langle L(\mu),\lambda\rangle}
=Y_\mu.
\]
Since $H_\mu$ has positive order,
Lemma~\ref{lem:realization-Lie-transform} gives
\[
\widehat{\mathfrak T}(F_2)
=\exp(\operatorname{ad}Y_\mu)\,\widehat{\mathfrak T}(F_1)
=\widetilde{NF}_\mu\bigl(\widehat{\mathfrak T}(F_1)\bigr).
\]
\end{proof}

\subsection{Formal normalization}\label{sec:formal-normalization}

We now apply Theorem~\ref{thm:onestep} repeatedly, visiting
the indices of $S$ one by one in the order $\prec$.
Each step leaves all components with preceding indices
unchanged. Hence every component of the transformed series
becomes fixed after finitely many steps, even when
infinitely many steps are needed, and the stabilized
components define a normal form. The normalizing
transformation is the ordered product of the corresponding
Lie transformations, which stabilizes in the same
componentwise sense.

\begin{theorem}[Formal normalization]\label{thm:formalnormalization}
Under the standing assumptions of this section, let
\[
F^{(0)}=A+\sum_{\substack{\mu\in S\\ \omega(\mu)>0}}
(F^{(0)}_\mu)_\mu\in\widehat\A_{S,L},
\]
where $A=(\lambda)_0+N$ is an admissible linear part, and let
$\mu_0\prec\mu_1\prec\cdots$ be the enumeration of $S$ introduced in
Subsection~\ref{subsec:onestep}; if $S$ is infinite, then
$\omega(\mu_k)\to\infty$ by \textup{(O2)}. Define recursively
\[
F^{(k+1)}=\exp(\operatorname{ad}H_k)F^{(k)},
\]
where $H_k=0$ if $\omega(\mu_k)=0$ or
$\langle L(\mu_k),\lambda\rangle=0$, and otherwise
\[
H_k=\Bigl(\frac{F^{(k)}_{\mu_k}}{\langle L(\mu_k),\lambda\rangle}\Bigr)_{\mu_k}.
\]
Then:
\begin{enumerate}
\item[(i)] $F^{(k+1)}$ is in normal form up to $\mu_k$ whenever
$\omega(\mu_k)>0$;
\item[(ii)] for every $r\le k$, the components of index $\mu_r$
satisfy $F^{(k+1)}_{\mu_r}=F^{(r+1)}_{\mu_r}$;
\item[(iii)] the stabilized components define an element
\[
F^{(\infty)}=\sum_{r}\bigl(F^{(r+1)}_{\mu_r}\bigr)_{\mu_r}
\in\widehat\A_{S,L}
\]
in Poincar\'e--Dulac normal form, with order-zero part $A$ and
$[(\lambda)_0,F^{(\infty)}]=0$;
\item[(iv)] for every $U\in\widehat\A_{S,L}$ and every index $\kappa$,
the $\kappa$-components of $\Phi_k(U)$ and $\Phi_k^{-1}(U)$, where
$\Phi_k=\exp(\operatorname{ad}H_k)\cdots\exp(\operatorname{ad}H_0)$,
are constant for $k$ large; the stable values define mutually inverse
Lie algebra automorphisms $\Phi$ and $\Phi^{-1}$ of $\widehat\A_{S,L}$,
and $F^{(\infty)}=\Phi(F^{(0)})$.
\end{enumerate}
For the formal Bruno--Witt algebra $\widehat{\mathcal B}$
\textup{(Corollary~\ref{cor:formalB})}, $\Phi$ is induced by an
invertible formal coordinate change tangent to the identity.
For
finite $S$, all products are finite.
\end{theorem}

\begin{proof}

We proceed inductively through the enumeration of $S$,
stopping at its last member when $S$ is finite.
Suppose that $F^{(k)}$ is in normal form up to every
index of positive order preceding $\mu_k$.

If $\omega(\mu_k)=0$, then $H_k=0$ and
$F^{(k+1)}=F^{(k)}$.
If $\omega(\mu_k)>0$ and
$\langle L(\mu_k),\lambda\rangle=0$, then again $H_k=0$,
and $F^{(k+1)}$ is in normal form up to $\mu_k$ by
Theorem~\ref{thm:onestep}\textup{(i)}.
Otherwise, the same conclusion follows from
Theorem~\ref{thm:onestep}\textup{(ii)}.
In all cases, the transformation preserves $A$ and
leaves all components with indices preceding $\mu_k$
unchanged. This proves (i) and (ii).

By (ii), the sequence $F^{(k)}$ stabilizes at every index, so
$F^{(\infty)}$ is well defined. Each of its components of positive
order is resonant, hence commutes with $(\lambda)_0$, and its
order-zero part $A$ commutes with $(\lambda)_0$ because
$[(\lambda)_0,N]=0$. Thus $[(\lambda)_0,F^{(\infty)}]=0$, and
$F^{(\infty)}$ is in Poincar\'e--Dulac normal form. This proves
(iii).

For (iv), fix $d\ge1$. Since $\omega(\mu_k)\to\infty$,
there exists $k_d$ such that every $H_k$ with $k>k_d$
has order at least $d$.
By Proposition~\ref{pro:formal}, every map
$\exp(\pm\operatorname{ad}H_k)$ preserves the order
of elements, in the sense that it does not decrease
their order, and its truncation to orders less than
$d$ depends only on the corresponding truncation
of its argument.

Moreover, for $k>k_d$,
\[
[\exp(\pm\operatorname{ad}H_k)U]_{<d}
=[U]_{<d}
\]
for every $U\in\widehat\A_{S,L}$.
Using
\[
\Phi_{k+1}
=\exp(\operatorname{ad}H_{k+1})\Phi_k,
\qquad
\Phi_{k+1}^{-1}
=\Phi_k^{-1}\exp(-\operatorname{ad}H_{k+1}),
\]
we obtain, for every $k\ge k_d$,
\[
[\Phi_k(U)]_{<d}=[\Phi_{k_d}(U)]_{<d},
\qquad
[\Phi_k^{-1}(U)]_{<d}
=[\Phi_{k_d}^{-1}(U)]_{<d}.
\]
Thus both sequences stabilize componentwise, and
their stable values define linear maps $\Phi$ and
$\Phi^{-1}$ on $\widehat\A_{S,L}$.

Since the bracket truncated to orders less than $d$
depends only on the corresponding truncations of
its arguments, we have
\[
[\Phi([U,V])]_{<d}
=[[\Phi(U),\Phi(V)]]_{<d}.
\]
Similarly, since $\Phi$ and $\Phi^{-1}$ preserve
truncations, the identities
\[
\Phi_k\Phi_k^{-1}
=\Phi_k^{-1}\Phi_k
=\operatorname{Id}
\]
imply
\[
[\Phi(\Phi^{-1}(U))]_{<d}
=[\Phi^{-1}(\Phi(U))]_{<d}
=[U]_{<d}.
\]
As $d$ is arbitrary, $\Phi$ and $\Phi^{-1}$ are
mutually inverse Lie algebra automorphisms.
Finally, since $F^{(k+1)}=\Phi_k(F^{(0)})$,
we obtain $F^{(\infty)}=\Phi(F^{(0)})$.

For $\widehat{\mathcal B}$, let $\psi_k=\psi_{H_k}$
be the change of variables of
Proposition~\ref{prop:formal-coordinate-change}.
Since pullbacks satisfy
\[
(\psi\circ\varphi)^*X=\varphi^*(\psi^*X),
\]
it follows from this proposition that
$
\Psi_k=\psi_0\circ\cdots\circ\psi_k
$
transforms $\widehat{\mathfrak T}(U)$ into
$\widehat{\mathfrak T}(\Phi_k U)$.

By Proposition~\ref{prop:formal-coordinate-change}(ii),
the $i$th components of $\psi_{k+1}$ and its inverse
differ from $y_i$ only in terms $y_i y^P$ with
$\|P\|\ge\omega(\mu_{k+1})$.
Since composition with a formal change of variables
tangent to the identity preserves this lower bound
on the order, the $i$th components of the differences
\[
\Psi_{k+1}-\Psi_k
=\Psi_k\circ\psi_{k+1}-\Psi_k
\]
and
\[
\Psi_{k+1}^{-1}-\Psi_k^{-1}
=\psi_{k+1}^{-1}\circ\Psi_k^{-1}-\Psi_k^{-1}
\]
also contain only terms $y_i y^P$ with
$\|P\|\ge\omega(\mu_{k+1})$.
Since $\omega(\mu_k)\to\infty$, every coefficient
of $\Psi_k$ and $\Psi_k^{-1}$ becomes fixed after
finitely many steps.
\end{proof}

Thus,  the whole procedure
can equally be carried out on the realized vector fields.

\begin{corollary}\label{cor:normalization_commutes}
In each of the cases \textup{(a)}, \textup{(b)} and
\textup{(c)}, the normalization of
Theorem~\ref{thm:formalnormalization} commutes with
$\widehat{\mathfrak T}$: the realized vector field
$\widehat{\mathfrak T}(F^{(\infty)})$ is obtained from
$\widehat{\mathfrak T}(F^{(0)})$ by the sequence of
realized normalization steps $\widetilde{NF}_{\mu_k}$,
where the steps corresponding to $H_k=0$ are understood
as identity transformations. Moreover,
\[
[\lambda\odot x,\widehat{\mathfrak T}(F^{(\infty)})]=0.
\]
In case \textup{(a)}, the resulting vector field is
in Poincar\'e--Dulac normal form in the classical sense.
\end{corollary}
\begin{proof}
The first assertion follows from
Theorem~\ref{thm:normalization_commutes} by induction
on $k$ and from the fact that $\widehat{\mathfrak T}$
acts componentwise.
By Theorem~\ref{thm:formalnormalization}(iii),
$[(\lambda)_0,F^{(\infty)}]=0$.
Since $\widehat{\mathfrak T}$ preserves brackets,
\[
[\lambda\odot x,\widehat{\mathfrak T}(F^{(\infty)})]
=
\widehat{\mathfrak T}
\bigl([(\lambda)_0,F^{(\infty)}]\bigr)=0.
\]
In case \textup{(a)}, $(\lambda\odot x)$ is the
semisimple part of the linear part of the realized
vector field, which proves the last assertion.
\end{proof}

\begin{corollary}\label{cor:family-NF}
In case \textup{(b)}, let $S=S_L$ and $W_\mu$ be as in
\eqref{eq:SL-Bruno}, so that $\A_{S,L}^{\mathrm{fin}}$ is the
Bruno--Witt algebra $\mathcal B_L$. Assume moreover that there is a
linear form $\eta:\Z^n\to\Z$ with $\eta(L(e_j))\ge1$ for
$j=1,\ldots,\ell$, and take $\omega(\mu)=|\mu|$. Write the realized
normal form as
\[
\widehat{\mathfrak T}(F^{(\infty)})
=\sum_{\mu\in S_L}
a^\mu\bigl(F^{(\infty)}_\mu\odot x\bigr)x^{L(\mu)}
=\sum_{P\in\mathbf N}\bigl(G_P(a)\odot x\bigr)x^P,
\]
where
\[
G_P(a)=
\sum_{\substack{\mu\in S_L\\L(\mu)=P}}
F^{(\infty)}_\mu a^\mu.
\]
Then each $G_P(a)$ is a polynomial in the parameters with
coefficients in $\C^n$, $G_P\ne0$ only for resonant exponents $P$,
and for every value $a^*\in\C^\ell$ of the parameters, the vector
field $\sum_P\bigl(G_P(a^*)\odot x\bigr)x^P$ is a formal
Poincar\'e--Dulac normal form of the member of the family with
parameters $a^*$, obtained from it by a sequence of formal Lie
transformations.
\end{corollary}
\begin{proof}
By Proposition~\ref{pro:specialization}, only finitely
many indices have a given exponent, so each $G_P(a)$
is a polynomial in the parameters.

For every $\mu\in S_L$ we have
\[
|\mu|\le\eta(L(\mu)).
\]
Consequently, for each fixed exponent $P$, only
finitely many normalization steps can contribute
to its coefficient. The same holds for the terms
of each realized Lie series, since every nonzero
generator has strictly positive $\eta$-degree.

Evaluation at $a=a^*$ therefore commutes with the
bracket, the realized Lie transformations and the
stabilization of coefficients. Hence the evaluated
sequence of Lie transformations maps the member
with parameters $a^*$ to
\[
\sum_{P\in\mathbf N}
\bigl(G_P(a^*)\odot x\bigr)x^P.
\]
By Theorem~\ref{thm:formalnormalization}(iii),
$G_P\ne0$ only for resonant exponents $P$.

It remains to identify the semisimple part of the
linear part of the resulting vector field.
Write $\eta(P)=\sum_{i=1}^n c_i p_i$.
Every parameter-dependent linear term has an
exponent $P=e_j-e_i$ satisfying
\[
\eta(P)=c_j-c_i>0.
\]
Thus, after ordering the coordinates according
to the weights $c_i$, all such linear terms
are strictly triangular.
Their sum is therefore nilpotent and, by resonance,
commutes with $(\lambda\odot x)$.
Consequently, $(\lambda\odot x)$ is the semisimple
part of the linear part of the resulting vector field,
which is therefore in Poincar\'e--Dulac normal form.
\end{proof}

Thus, under the assumptions of
Corollary~\ref{cor:family-NF}, a single normalization
procedure in the discrete Witt algebra, involving
only numerical coefficient vectors, yields a formal
normal form of every member of the family.
This provides an algebraic framework for the
parametric normal form computations of
\cite{PetekRomanovski2026}.

The formal normal form need not be unique.
The construction fixes an ordering of $S$ and
chooses zero generators at resonant indices.
With these choices, $F^{(\infty)}$ is uniquely
determined by $F^{(0)}$, but the construction
does not classify the remaining resonant terms
under all possible formal transformations.
In case \textup{(P)}, normalization index by index
may also produce a different, though formally
equivalent, normal form from that obtained by
normalization exponent by exponent.
If $\lambda=0$, every index is resonant, and the
theorem leaves $F^{(0)}$ unchanged.
Further reduction in the presence of a purely
nilpotent linear part requires an additional
normal form style and is not considered here.

\subsection{Finite-dimensional closure and polynomial normal forms}
\label{subsec:finite-closure-polynomial-NF}

We now give a condition under which normalization terminates inside
the discrete Witt algebra $\A_{S,L}^{\mathrm{fin}}$ of finite sums.
Throughout this subsection the linear part is $A=(\lambda)_0$, so
$N=0$ in \eqref{eq:admissible-linear}. We first obtain a normal form
with finite support using only the coefficient bracket and the
order; polynomial normal forms then follow from the realization.

\begin{proposition}[Finite-dimensional discrete normalization]
\label{prop:finite-closure-polynomial-NF}
Let $\A_{S,L}^{\mathrm{fin}}$ satisfy \textup{(H1)} and \textup{(H2)},
and let $\omega:S\to\mathbb N_0$ satisfy \textup{(O1)}. Consider
\[
F=A+\sum_{j=1}^{r}(F_{\mu_j})_{\mu_j},
\qquad A=(\lambda)_0,
\]
where $\lambda\in W_0$, $F_{\mu_j}\in W_{\mu_j}$ and
$\omega(\mu_j)>0$. Suppose that the Lie subalgebra
\[
\mathfrak h=\operatorname{Lie}\bigl\langle(F_{\mu_1})_{\mu_1},\ldots,
(F_{\mu_r})_{\mu_r}\bigr\rangle\subseteq\A_{S,L}^{\mathrm{fin}}
\]
is finite-dimensional. Then finitely many Lie transformations with
homogeneous generators in $\mathfrak h$ transform $F$ into
\[
F_{\mathrm{NF}}=A+Z,\qquad Z\in\mathfrak h,\qquad [A,Z]=0 .
\]
Every normalizing Lie transformation
$\exp(\operatorname{ad}H)$ is given by a finite sum
on $\C A+\mathfrak h$, and every intermediate
element belongs to $A+\mathfrak h$.
 In particular,
$F_{\mathrm{NF}}$ has finite support and is in Poincar\'e--Dulac
normal form.
\end{proposition}
\begin{proof}
The conclusion is immediate if $\mathfrak h=\{0\}$. 
Since the generators are homogeneous and every nonzero
bracket of homogeneous elements is homogeneous, the
Lie algebra $\mathfrak h$ is spanned by homogeneous
Lie words in the generators. Hence
\[
\mathfrak h=\bigoplus_{\mu\in\Gamma}\mathfrak h_\mu,
\qquad
\mathfrak h_\mu=\mathfrak h\cap\A_\mu,
\qquad
\Gamma=\{\mu\in S:\mathfrak h_\mu\ne\{0\}\}.
\]
In particular, every homogeneous component of an element
of $\mathfrak h$ belongs to $\mathfrak h$.
Since $\mathfrak h$ is finite-dimensional, $\Gamma$ is
finite. Moreover, by \textup{(O1)}, every nonzero Lie
word of length $k$ in the generators has order at
least $k$. Thus $\omega(\mu)>0$ for every $\mu\in\Gamma$.

By \eqref{eq:bracket}, $[A,(G)_\mu]=\langle L(\mu),\lambda\rangle
(G)_\mu$. Thus $\mathfrak h$ is invariant under
$\operatorname{ad}A$, and $\mathfrak g=\C A+\mathfrak h$ is a
finite-dimensional Lie algebra; all Lie exponentials in this proof
act on $\mathfrak g$, and no formal series are needed. 

Put $d=\max_{\mu\in\Gamma}\omega(\mu)$.
Since every homogeneous component of an element
$H\in\mathfrak h$ has positive order, bracketing
with $H$ increases the order of every nonzero
homogeneous component by at least one.
 Since
$[H,A]\in\mathfrak h$, it follows by induction that every element of
$(\operatorname{ad}H)^k\mathfrak g$, $k\ge1$, lies in $\mathfrak h$ and
has only components of order at least $k$. As no index in $\Gamma$ has
order greater than $d$, we get $(\operatorname{ad}H)^{d+1}\mathfrak g
=\{0\}$. Hence $\exp(\operatorname{ad}H)$ is a finite sum on
$\mathfrak g$ and preserves $A+\mathfrak h$.

Order the finite set $\Gamma$ by $\prec$ and normalize index by
index. Suppose that the current element is
$G=A+\sum_{\nu\in\Gamma}(G_\nu)_\nu\in A+\mathfrak h$. At a
nonresonant index $\mu\in\Gamma$, choose
\begin{equation}\label{eq:finite-closure-homological-generator}
H_\mu=\Bigl(\frac{G_\mu}{\langle L(\mu),\lambda\rangle}\Bigr)_\mu
\in\mathfrak h_\mu .
\end{equation}
Then $[H_\mu,A]=-(G_\mu)_\mu$.
Every nonzero component of $[H_\mu,G-A]$ and of
$(\operatorname{ad}H_\mu)^kG$, $k\ge2$, has order
strictly greater than $\omega(\mu)$.
Therefore $\exp(\operatorname{ad}H_\mu)G$ removes
the component of index $\mu$ and preserves all
components with preceding indices.
 At a resonant
index we use the identity transformation. Each transformed element
remains in $A+\mathfrak h$, so its support is contained in
$\{0\}\cup\Gamma$. After at most $|\Gamma|$ steps, all remaining
components of positive order are resonant, so
\[
Z\in\bigoplus_{\substack{\mu\in\Gamma\\
\langle L(\mu),\lambda\rangle=0}}\mathfrak h_\mu ,
\]
which proves the assertion.
\end{proof}

This argument applies to every discrete Witt algebra satisfying
\textup{(H1)}, \textup{(H2)} and \textup{(O1)}. It requires neither
an additive index set, nor \textup{(O2)}, nor a realization by vector
fields. At this level, the conclusion is finiteness of the support.
To obtain polynomial normal forms, we use the realization.

\begin{corollary}[Polynomial normal forms]
\label{cor:finite-closure-polynomial-realization}
Let $F\in\mathcal B$ satisfy the hypotheses of
Proposition~\ref{prop:finite-closure-polynomial-NF}, where
$\mathcal B$ is the polynomial Bruno--Witt algebra and
$\omega=\operatorname{ord}$. Then the polynomial vector field
$X=\mathfrak T(F)$ has the polynomial Poincar\'e--Dulac normal form
$X_{\mathrm{NF}}=\mathfrak T(F_{\mathrm{NF}})$.
\end{corollary}

\begin{proof}
By Proposition~\ref{pro:BW}, $\mathfrak T$ is a faithful
realization of $\mathcal B$ by polynomial vector fields;
it maps $A=(\lambda)_0$ to the diagonal field
$(\lambda\odot x)$.
Since $F_{\mathrm{NF}}$ has finite support and
$[A,F_{\mathrm{NF}}]=0$, its realization is polynomial
and commutes with $(\lambda\odot x)$.

Each normalizing generator $H_\mu$ has positive order,
so $h_\mu=\mathfrak T(H_\mu)$ is a polynomial vector
field whose components contain only terms $x_ix^P$
with $\|P\|\ge1$.
\end{proof}

Although the normalizing generators are polynomial
and the corresponding adjoint exponential operators
are given by finite sums on $\C A+\mathfrak h$,
the induced changes of coordinates need not be
polynomial. Indeed, the nilpotency of
$\operatorname{ad}H$ on $\C A+\mathfrak h$ does not
imply that the series $\exp(D_h)y_i$ terminate,
where $h=\mathfrak T(H)$.

Faithfulness also gives
\[
\mathfrak T(\mathfrak h)
=\operatorname{Lie}\bigl\langle\mathfrak T((F_{\mu_1})_{\mu_1}),
\ldots,\mathfrak T((F_{\mu_r})_{\mu_r})\bigr\rangle\cong\mathfrak h .
\]
Thus the criteria of \cite[Theorems~3.1 and~4.6]{Arzhanetal2025}  can be used in some cases  to verify the finite-dimensionality hypothesis.

\begin{example}[Nonresonant terms and a finite discrete normal form]
\label{ex:AGL-polynomial-normal-form}
Work in the polynomial Bruno--Witt algebra in two variables. Set
\[
\lambda=\gamma=(1,-1),\qquad \beta=(0,1),\qquad
q=(1,0),\qquad p=(0,1),
\]
and define $A=(\lambda)_0$, $U=(\gamma)_q$ and $V=(\beta)_p$.
Consider
\begin{equation}\label{eq:AGL-example}
F=A+aU+bV,\qquad a,b\in\C,\quad ab\ne0 .
\end{equation}
Since $\langle q,\lambda\rangle=1$ and $\langle p,\lambda\rangle=-1$,
we have $[A,U]=U$ and $[A,V]=-V$, so both nonlinear terms are
nonresonant. The coefficient \eqref{eq:BPQ} gives
\[
B_{q,p}(\gamma,\beta)=\langle p,\gamma\rangle\beta
-\langle q,\beta\rangle\gamma=-\beta .
\]
Hence, with $W=(-\beta)_{p+q}$, we obtain $[U,V]=W$ and
$[U,W]=[V,W]=0$. The elements $U,V,W$ are nonzero and
have distinct degrees, so
\[
\mathfrak h=\operatorname{Lie}\langle U,V\rangle
=\operatorname{span}_{\C}\{U,V,W\}
\]
is isomorphic to the three-dimensional Heisenberg
Lie algebra, with $\Gamma=\{p,q,p+q\}$.
Moreover, $\langle p+q,\lambda\rangle=0$, so
$[A,W]=0$, and the component of degree $p+q=(1,1)$
is resonant.

Under $\mathfrak T$, the elements $U$ and $V$ are the derivations of
\cite[Example 1]{Arzhanetal2025}. Their
finite-dimensionality test can be read off from the degrees and
coefficient vectors: $\gamma$ and $\beta$ are not proportional,
$\langle q,\beta\rangle=0$, and
$\langle p+rq,\gamma\rangle=-1+r$. Thus
\cite[Theorem~2]{Arzhanetal2025} applies with the smallest
nonnegative integer $r=1$, and \cite[Proposition~2]{Arzhanetal2025}
gives dimension $r+2=3$, in agreement with the discrete computation.

We now normalize \eqref{eq:AGL-example}  inside $\C A+\mathfrak h$.
In the ordering $\prec$, the index $p$ precedes $q$. The generator at
$p$ is $H_p=-bV$, and
\[
[H_p,F]=-bV+abW,\qquad [H_p,[H_p,F]]=0,
\]
so that $F^{(1)}=\exp(\operatorname{ad}H_p)F=A+aU+abW$. At $q$ the
generator is $H_q=aU$, and
\[
[H_q,F^{(1)}]=-aU,\qquad [H_q,[H_q,F^{(1)}]]=0 .
\]
The resulting normal form is
\begin{equation}\label{eq:AGL-polynomial-NF}
F_{\mathrm{NF}}=\exp(\operatorname{ad}H_q)F^{(1)}=A+abW
=(\lambda)_0+(-ab\beta)_{(1,1)} .
\end{equation}
Both Lie series terminate after the first bracket. 

The normalization \emph{ was performed in the abstract settings} but now we 
apply the
realization map and obtain
\[
X=\mathfrak T(F)=\binom{x+ax^2}{-y-axy+by^2}=\binom{x}{-y}+\binom{a}{a}\odot\binom{x}{y} x + \binom{0}{b}\odot\binom{x}{y} y\]
and
\[X_{\mathrm{NF}}=\mathfrak T(F_{\mathrm{NF}})
=\binom{x}{-y-abxy^2}.
\]
Thus the initial vector field has two nonresonant quadratic terms,
whereas its polynomial normal form contains a resonant cubic term.

The time-one flows of $\mathfrak T(H_p)=(0,-by^2)$ and
$\mathfrak T(H_q)=(ax^2,-axy)$ are, respectively,
\[
\Psi_p(u,v)=\Bigl(u,\ \frac{v}{1+bv}\Bigr),
\qquad
\Psi_q(u,v)=\Bigl(\frac{u}{1-au},\ v(1-au)\Bigr).
\]
Set $\Psi=\Psi_p\circ\Psi_q$. Since pullbacks reverse the order of
composition, $\Psi^*X=X_{\mathrm{NF}}$. Explicitly, the coordinate
change is
\begin{equation}\label{eq:AGL-change}
x=\frac{u}{1-au},\qquad y=\frac{v(1-au)}{1+bv(1-au)},
\end{equation}
and it transforms the original system into $\dot u=u$,
$\dot v=-v-abuv^2$.  Hence $\Psi$ is a local
analytic coordinate change tangent to the identity, although it is
not polynomial.
\end{example}

{
\begin{example}[Superintegrable Hamiltonian systems at a $1:2$ resonance]
\label{ex:superintegrable-cases}
In \cite{SuperInt} inside the  family  of  of maximally superintegrable
Hamiltonian systems
\[
\dot x_k=x_k\Bigl(\lambda_k+\sum_Q F_{Q,k}x^Q\Bigr),\qquad
\lambda=(1,-1,2,-2),
\]
it was  found a family which as an element of  polynomial Bruno–Witt is written as 
\[
F=(\lambda)_0+a\,U_1+a\,U_2+a\,V_1+a\,V_2+2a^2W,
\]
with $U_1=(e_1)_{(-1,0,1,1)}$, $U_2=(-e_2)_{(0,-1,1,1)}$,
$V_1=(\delta)_{(1,0,0,0)}$, $V_2=(\delta)_{(0,1,0,0)}$,
$W=(\delta)_{(0,0,1,1)}$, $\delta=(0,0,1,-1)$ and $a\neq0$. Every degree $\mu$ above satisfies
$\langle\mu,\delta\rangle=0$, and the only nonzero brackets are
$[U_1,V_1]=W$ and $[U_2,V_2]=-W$. Thus $\mathfrak h$ is the
five-dimensional Heisenberg algebra with centre $\C W$. Only the degree of
$W$ is resonant. With
$H=-aU_1+aU_2+aV_1-aV_2$ we have $[H,(\lambda)_0]=-(F-(\lambda)_0-2a^2W)$, and
\[
\exp(\operatorname{ad}H)F=(\lambda)_0.
\]
So the system is linearizable, and the resonant term $2a^2W$ is cancelled
by the brackets of the nonresonant terms. Compare
Example~\ref{ex:AGL-polynomial-normal-form}, where the Heisenberg bracket
creates a resonant term instead.

It is worth noting that the realizations of $U_1$ and
$U_2$ are homogeneous derivations of type~I in the
terminology of \cite{Arzhanetal2025}, whereas those of
$V_1$, $V_2$ and $W$ are of type~II.
Thus the Lie algebra $\mathfrak h$ is generated by
homogeneous derivations of both types and falls outside
the scope of the finite-dimensionality criteria of
Theorems~1 and~2 of that paper.
It provides a concrete example related to the mixed
case formulated as Problem~1 in
\cite[Section~7]{Arzhanetal2025}, arising naturally
in the study of linearizability of Hamiltonian systems.
\end{example}
}

\section{Concluding remarks}\label{sec:conclusions}

We have introduced discrete Witt algebras, determined by an index
set $S\subseteq\Z^\ell$, a degree map $L:\Z^\ell\to\C^n$ and
coefficient spaces $W_\mu$ depending on the index, and we have shown
that they provide a common algebraic framework for several
constructions that have so far been treated separately: the
generalized Witt algebras of Kawamoto and \DJ okovi\'c--Zhao, the
Lie bracket on the  space of homogeneous symbols, the
parameter-indexed generalized vector fields used for normal forms of
families, and quasi-polynomial vector fields. The key observation is
that the bracket of two homogeneous elements depends only on the
coefficient vectors and on the exponents $L(\mu)$, $L(\nu)$, so that
it can be computed without differentiation, while the indices keep
apart contributions with equal exponents.
The cancellation condition \textup{(C)} characterizes
when the natural embedding of a discrete Witt algebra
into the corresponding generalized Witt algebra
preserves the Lie bracket. Together with the
nondegeneracy condition \textup{(N)}, it yields a
faithful realization by vector fields. In the case
of the Bruno set, the cancellation condition reflects
the fact that the Lie bracket of polynomial vector
fields is again a polynomial vector field.

The abstract formulation also clarifies the relationship
between the phase-space and parameter-space descriptions
observed in \cite{PetekRomanovski2026}. \emph{Both descriptions
arise from the same element of a discrete Witt algebra:
the former through its realization by vector fields,
and the latter through its representation by
vector-valued series in the parameters.}
While the parameter-space description eliminates the
phase variables from normal form computations, the
abstract formulation goes one step further: the
computations involve only numerical coefficient vectors,
their indices, and the degree map $L$.
Thus neither phase nor parameter variables need to be
explicitly involved in the computation of Lie brackets
and normal forms.

On this basis, Poincar\'e--Dulac normalization reduces
to a sequence of homological equations
\[
\langle L(\mu),\lambda\rangle c=b,
\]
one for each nonresonant index, which are solved by
scalar division of coefficient vectors.
The construction requires no explicit use of filtration
topologies or completeness: the finite decomposition
property ensures that the bracket is well defined,
while the additivity of orders and the finiteness of
their sublevel sets allow formal Lie transformations
and their successive compositions to be constructed
by stabilization of components.

For a family of systems, the normal form of the whole family is a
single element with numerical coefficients, and it specializes to
a normal form of every member whenever the specialization is
well defined. Finite-dimensional Lie closure at the level of
indices yields normal forms with finite support and, in the
Bruno--Witt realization, polynomial normal forms.

		\section*{Acknowledgments}
		The second  author acknowledges the  support  by the Slovenian Research and Innovation  Agency (core research program P1-0288)  	{
	and by  the  COST} (European Cooperation in Science and Technology)
		actions CA15140 (Improving Applicability of Nature-Inspired Optimisation
		by Joining Theory and Practice (ImAppNIO)) and IC1406 (High-Perfor\-mance Modelling and Simulation for Big Data Applications (cHiPSet)).
The third author acknowledges the  support by the Slovenian Research  and Innovation  Agency (core research program P1-0306). 
		Both authors are also supported by the project  101183111-DSYREKI-HORIZON-MSCA-2023-SE-01 “Dynamical Systems and Reaction Kinetics Networks”.

\end{document}

\bibitem{BruB}
A.~D. Bruno.
\newblock Analytic form of differential equations. {I, II}.
\newblock {\em Trudy Moskovskogo Matematicheskogo Obshchestva},
  25:119--262, 1971.
\newblock In Russian; original pagination.

\bibitem{BruB2}
A.~D. Bruno.
\newblock Analytic form of differential equations.
\newblock {\em Trudy Moskovskogo Matematicheskogo Obshchestva},
  26:199--239, 1972.
\newblock Continuation; in Russian.

\bibitem{Bru}
A.~D. Bruno.
\newblock {\em Local Methods in Nonlinear Differential Equations}.
\newblock Springer Series in Soviet Mathematics.
  Springer-Verlag, Berlin, 1989.
\newblock Translation of the Russian edition, A Local Method of Nonlinear
  Analysis for Differential Equations, Nauka, Moscow, 1979.

\bibitem{RW}
Valery~G. Romanovski and Sebastian Walcher.
\newblock {Poincar{\'e}--Dulac} normal forms: Formal and analytic aspects,
  2026.
\newblock arXiv:2510.00925v2, 23 August 2026.

\bibitem{Zung}
Nguyen~Tien Zung.
\newblock Convergence versus integrability in {Poincar{\'e}--Dulac}
  normal form.
\newblock {\em Mathematical Research Letters}, 9(2--3):217--228, 2002.

\bibitem{St2}
Laurent Stolovitch.
\newblock Progress in normal form theory.
\newblock {\em Nonlinearity}, 22(7):R77--R99, 2009.

\bibitem{Walcher1991}
Sebastian Walcher.
\newblock On differential equations in normal form.
\newblock {\em Mathematische Annalen}, 291:293--314, 1991.

\bibitem{Bru62}
A.~D. Bruno.
\newblock Asymptotic behavior of solutions of systems of differential
  equations.
\newblock {\em Doklady Akademii Nauk SSSR}, 143(4):763--766, 1962.
\newblock In Russian.

\bibitem{PetekRomanovski2026}
Tatjana Petek and Valery~G. Romanovski.
\newblock On computations of {Poincar{\'e}--Dulac} normal forms.
\newblock {\em Journal of Differential Equations}, 452:113781, 2026.

\bibitem{GrasicJarrahRomanovski2025}
Mateja Gra{\v{s}}i{\v{c}}, Abdul~Salam Jarrah, and Valery~G. Romanovski.
\newblock First integrals and invariants of systems of ordinary
  differential equations.
\newblock {\em Mathematics}, 13(21):3485, 2025.

\bibitem{GrasicJarrahRomanovski2026}
Mateja Gra{\v{s}}i{\v{c}}, Abdul~Salam Jarrah, and Valery~G. Romanovski.
\newblock Invariants and reversibility in polynomial systems of {ODEs}.
\newblock {\em Journal of Differential Equations}, 485:114782, 2026.

\bibitem{DjokovicZhao1998}
Dragomir~{\v Z}. {\DJ}okovi{\'c} and Kaming Zhao.
\newblock Derivations, isomorphisms, and second cohomology of generalized
  {Witt} algebras.
\newblock {\em Transactions of the American Mathematical Society},
  350(2):643--664, 1998.

\bibitem{Kawamoto1986}
N.~Kawamoto.
\newblock Generalizations of {Witt} algebras over a field of characteristic
  zero.
\newblock {\em Hiroshima Mathematical Journal}, 16(2):417--426, 1986.

\bibitem{Campiletal1999}
Antonio Campillo, Janusz Grabowski, and Gerd M{\"u}ller.
\newblock Derivation algebras of toric varieties.
\newblock {\em Compositio Mathematica}, 116(2):119--132, 1999.

\bibitem{Arzhanetal2025}
Ivan Arzhantsev, Sergey~A. Gaifullin, and Viktor~E. Lopatkin.
\newblock On finite-dimensional homogeneous {Lie} algebras of derivations
  of polynomial rings.
\newblock {\em Izvestiya: Mathematics}, 89(3):425--441, 2025.

\bibitem{Broer1981}
Henk Broer.
\newblock Formal normal form theorems for vector fields and some consequences
  for bifurcations in the volume preserving case.
\newblock In David Rand and Lai-Sang Young, editors,
  {\em Dynamical Systems and Turbulence, Warwick 1980},
  volume 898 of {\em Lecture Notes in Mathematics},
  pages 54--74. Springer, Berlin, Heidelberg, 1981.

\bibitem{PaulSauzin2017}
Thierry Paul and David Sauzin.
\newblock Normalization in {Lie} algebras via mould calculus and applications.
\newblock {\em Regular and Chaotic Dynamics}, 22(6):616--649, 2017.

\bibitem{Gaeta2001LieReduction}
Giuseppe Gaeta.
\newblock Algorithmic reduction of {Poincar{\'e}--Dulac} normal forms and
  {Lie} algebraic structure.
\newblock {\em Letters in Mathematical Physics}, 57:41--60, 2001.

\bibitem{PoinsotDuchampTollu2010}
Laurent Poinsot, G{\'e}rard H.~E. Duchamp, and Christophe Tollu.
\newblock M{\"o}bius inversion formula for monoids with zero.
\newblock {\em Semigroup Forum}, 81(3):446--460, 2010.

\bibitem{Murdock2003}
James Murdock.
\newblock {\em Normal Forms and Unfoldings for Local Dynamical Systems}.
\newblock Springer Monographs in Mathematics. Springer, New York, 2003.

\end{thebibliography}
\endgroup

\end{document}